\documentclass[10pt]{amsart}
\usepackage[margin=1in]{geometry}
\usepackage{amsmath,amssymb,amsthm,mathtools}
\usepackage{enumitem,shuffle,xcolor,needspace}
\usepackage{tikz}
\usepackage{tikz-cd}
\usepackage[edges]{forest}

\usepackage{subcaption}
\usepackage{ytableau}
\ytableausetup{boxsize=2.6pt,boxframe=0.3pt,aligntableaux=top}

\usepackage[colorlinks=true,linkcolor=blue!50!black,citecolor=blue!50!black,urlcolor=blue!50!black]{hyperref}

\usepackage{comment}
\forestset{lr/.style={for tree={circle,draw,minimum size=4.4pt,inner sep=0pt,l sep=2.3mm,s sep=8mm}},rec/.style={fill=black},l/.style={label={right:#1}},cut/.style={edge={dashed}}}
\forestset{
  sub/.style={draw=lrred,edge={line width=0.45pt,lrred}},
  subtop/.style={draw=lrred,fill=lrred},
}

\definecolor{pblue}{RGB}{31,84,155}
\definecolor{pgreen}{RGB}{30,120,60}

\usepackage{record_NCSym_figures}

\newcommand{\vc}[1]{$\vcenter{\hbox{#1}}$}

\theoremstyle{definition}
\newtheorem{thm}{Theorem}[section]
\newtheorem{introthm}{Theorem}

\newtheorem{prop}[thm]{Proposition}
\newtheorem{lem}[thm]{Lemma}
\newtheorem{cor}[thm]{Corollary}
\newtheorem{conj}[thm]{Conjecture}
\newtheorem*{conj*}{Conjectures}
\newtheorem{defn}[thm]{Definition}
\newtheorem{ex}[thm]{Example}

\theoremstyle{remark}
\newtheorem{rem}[thm]{Remark}

\definecolor{lrred}{RGB}{158,18,52}
\definecolor{lrblue}{RGB}{33,87,146}
\definecolor{lrgreen}{RGB}{0,117,89}

\newcommand{\dfn}[1]{\textcolor{lrred}{\emph{#1}}}
\newcommand{\Hck}{\mathcal H_{CK}}
\newcommand{\bp}{\mathbf p}
\newcommand{\bh}{\mathbf h}
\newcommand{\cR}{\mathcal R}
\newcommand{\coR}{\cR^{\operatorname{co}}}
\newcommand{\NCSym}{\mathrm{NCSym}}
\newcommand{\RQSym}{\mathrm{RQSym}}
\newcommand{\QSym}{\mathrm{QSym}}
\newcommand{\NSym}{\mathrm{NSym}}
\newcommand{\Sym}{\mathrm{Sym}}
\newcommand{\std}{\operatorname{std}}
\newcommand{\sub}{\operatorname{sub}}
\newcommand{\Bp}{B_+}
\newcommand{\Q}{\mathbb Q}

\newcommand{\bbE}{\mathbb E}

\DeclareMathOperator{\Foata}{Foata}
\newcommand{\peel}{\operatorname{peel}}
\newcommand{\Nplus}{N_+}
\newcommand{\Qplus}{Q_+}

\title[Record partitions determine rooted forests]{
 Record partitions determine rooted forests:\\ a Hopf-algebraic approach}
\author[A. Lillo  \and M. Rosas]{Adrián Lillo  \and Mercedes Rosas}  

\address{Departamento de Álgebra, Universidad de Sevilla, España}
\email{alillo@us.es, mrosas@us.es}

\begin{document}

\begin{abstract}
A record of a labeled rooted forest is a vertex whose label exceeds those of its ancestors. Cutting above the records splits the forest into bonsai trees, whose label sets form its record partition. Using a Hopf morphism from the Connes--Kreimer algebra to the dual of the symmetric functions in noncommuting variables, we prove that a rooted forest is determined, up to isomorphism, by the record partitions of its labelings, counted with multiplicity. 
We conjecture that the expected numbers of bonsai trees of each order determine a tree, and verify this up to $26$ vertices.
\end{abstract}

 \maketitle


\section{Introduction}
Let $F$ be a rooted forest of order $n$, and let $L$ be a labeling of $F$, a bijection from its vertices to $[n]$. A vertex of $F$ is a \dfn{record} if its label is larger than those of all its ancestors.  If we cut the edge above each record that is not a root, the labeled rooted forest breaks into trees, each having its root as its only record, its \dfn{bonsai trees}.  The label sets of the bonsai trees of $F$ define a set partition of $[n]$, the \dfn{record partition} $\pi_F(L)$ (Example~\ref{ex:record_partition}). 
 We ask whether a rooted forest can be recovered from the multiset of the record partitions of all its labelings, and show, using the Hopf algebra of unlabeled rooted forests of Connes and Kreimer, that it can, up to isomorphism.

Records of labeled trees have been studied from several points of view~\cite{KM91,LRT25a,DLPRT26}, and their number has the same distribution as the number of cuts in the random cutting of trees of Meir and Moon~\cite{MM70,Jan06}.

We define a \dfn{peeling} of a rooted forest as a sequence of rooted subtrees, its \dfn{pieces}, obtained by repeatedly removing a vertex, the root of its piece, together with all its remaining descendants, until nothing is left. We list the pieces in reverse order of removal (Figure~\ref{fig:peeling}), and write $\peel_c(F)$ for the number of peelings of $F$ whose pieces have sizes $c=(c_1,\dots,c_k)$, in this order. Peelings are the combinatorial core of this paper. Peelings count labelings by record partition. To see this, define the \dfn{Foata composition} of a set partition as the composition that lists the sizes of its blocks in decreasing order of their largest elements. We name it in honor of Dominique Foata and his fundamental transformation.

\begin{introthm}[Theorem~\ref{thm:uniform}]\label{thmA}
	Let $\sigma$ be a set partition of $[n]$ with Foata composition $(c_1,\dots,c_k)$. The number of labelings of a rooted forest $F$ of order $n$ with record partition $\sigma$ is
	$
		(c_1-1)!\cdots(c_k-1)!\;\peel_{(c_k,\dots,c_1)}(F).
	$
\end{introthm}

We define the \dfn{record symmetric function $\cR_F$} of a rooted forest $F$  as the sum, over all labelings $L$ of $F$, of the power sums in noncommuting variables indexed by the \dfn{record partition} of the labeled rooted forest, $\cR_F=\sum_L\bp_{\pi_F(L)}$ (Definition~\ref{def:R}). We show that the numbers of peelings and the record symmetric function determine each other (Corollary~\ref{cor:peeling}). By construction,  $\cR_F$ depends only on the unlabeled rooted forest $\overline F$ underlying $F$ (Example \ref{ex:four}).

We show that $\cR_F$ is a complete invariant of rooted forests (Theorem~\ref{thmC}). The proof takes place not in $\NCSym$, the space of symmetric functions in noncommuting variables~\cite{Wol36,RS06,BRRZ}, but in its graded dual $\NCSym^*$, whose Hopf algebra structure captures the combinatorics of records. 
The \dfn{dual map} $\NCSym\to\NCSym^*$ is the linear isomorphism that sends each power sum $\bp_\pi$ to its dual functional $\bp^*_\pi$. In the basis of dual power sums, the product of $\NCSym^*$ is the shuffle product~\cite{BHRZ,BZ}.

The \dfn{dual record symmetric function} of $F$ is the image of $\cR_F$ under the dual map, $\cR^*_F=\sum_L\bp^*_{\pi_F(L)}.$ We show that disjoint unions of rooted forests correspond to the shuffle product of $\NCSym^*$ (Proposition~\ref{prop:mult}), admissible cuts to the coproduct of $\NCSym^*$ (Theorem~\ref{thm:hopf}), and grafting  onto a new root to a $1$-cocycle of $\NCSym^*$ (Lemma~\ref{lem:cocycle} and Theorem~\ref{thm:NCSYMD_universal}(a)).  

Let $\Hck$ be the \dfn{Connes--Kreimer Hopf algebra} of unlabeled rooted forests~\cite{Kre98,CK98}. Its \dfn{grafting operator} $\Bp$, which joins the roots of a forest to a new root, is a $1$-cocycle. By the universal property of Connes and Kreimer, for every commutative Hopf algebra $H$ with a $1$-cocycle $C$, there is a unique morphism of Hopf algebras $f\colon\Hck\to H$ with $f\circ\Bp=C\circ f$~\cite[Theorem~2]{CK98}. Its counterpart in $\NCSym^*$ is the \dfn{grafting operator} $\Nplus$, which records the effect on record partitions of grafting a labeled forest onto a new root (Lemma~\ref{lem:cocycle}).

We introduce the \dfn{record map} as the morphism of graded Hopf algebras $\cR^*\colon\Hck\to\NCSym^*$ that sends each unlabeled rooted forest $\overline F$ to its dual record symmetric function $\cR^*_{\overline F}$. Theorem~\ref{thmA} describes its image. The dual record symmetric function of a rooted forest is a linear combination of the \dfn{dual record power sums}  $\mathbf P^*_c$, the sums of the dual power sums over the set partitions with Foata composition $c$, with coefficients given by numbers of peelings (Corollary~\ref{cor:expansion}). A combination of rooted forests lies in the kernel of the record map exactly when its numbers of peelings vanish (Corollary~\ref{cor:kernel}). The image of the record map is the Hopf algebra of \dfn{record quasisymmetric functions} $\RQSym$. It has the dual record power sums as a basis, in which they multiply by shuffling their compositions and comultiply by deconcatenating them.

A \dfn{weak $P$-partition} of a rooted forest $F$ is a map $f$ from its vertices to the positive integers that weakly increases away from the roots. Their generating function $\Gamma(F)=\sum_f\prod_vx_{f(v)}$ is the \dfn{weak order quasisymmetric function} of Hasebe and Tsujie~\cite{HT17}. Grafting acts on it through the \dfn{grafting operator} $\Qplus$ of $\QSym$, defined on the monomial basis by $\Qplus(1)=M_{(1)}$ and
$
	\Qplus(M_\alpha)=M_{(1,\alpha_1,\dots,\alpha_k)}+M_{(\alpha_1+1,\alpha_2,\dots,\alpha_k)}.
$
In other words, the new root takes the smallest value of a weak $P$-partition, either alone or together with the smallest existing values.

\begin{introthm}[Theorems~\ref{thm:NCSYMD_universal}, \ref{thm:theta} and~\ref{thm:rqsym}]\label{thmB}
	The record map is the unique morphism of Hopf algebras $\Hck\to\NCSym^*$ that intertwines the grafting operators $\Bp$ and $\Nplus$. The universal morphism $\mathcal U\colon\NCSym^*\to\QSym$ of Aguiar, Bergeron and Sottile~\cite{ABS06} restricts to an isomorphism of Hopf algebras from $\RQSym$ onto $\QSym$, and $\Gamma=\mathcal U\circ\cR^*$. In particular, $\Gamma$ is the unique morphism of Hopf algebras $\Hck\to\QSym$ that intertwines the grafting operators $\Bp$ and $\Qplus$.
\end{introthm}

The morphism $\mathcal U$ depends on the choice of a character of $\NCSym^*$. We use the character $\zeta$ with $\zeta(\bp^*_\sigma)=1/n!$ for $\sigma\in\Pi_n$ (Section~\ref{sec:ppart}).  Once $\Nplus$ and $\Qplus$ are known to be $1$-cocycles (Lemmas~\ref{lem:cocycle} and~\ref{lem:Qplus}), both uniqueness statements follow from the universal property of Connes and Kreimer.

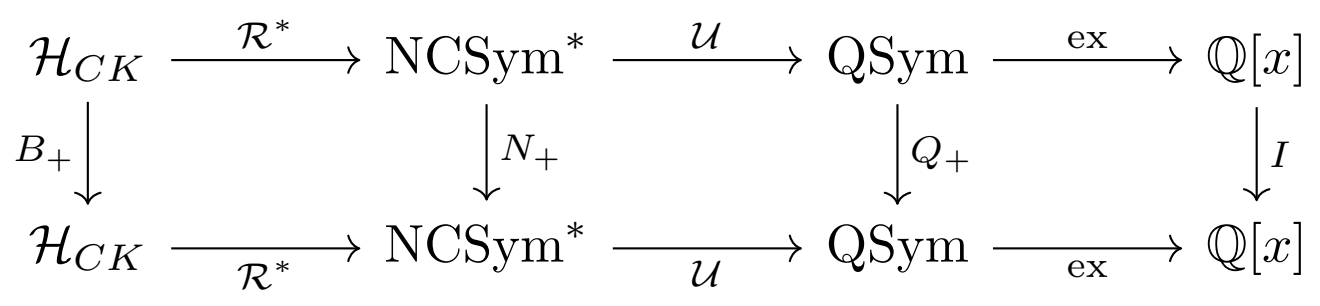
\begin{figure}[h!]
    \centering
\begin{tikzcd}[column sep=large]
	\Hck \arrow[r,"\cR^*"] \arrow[d,"\Bp"'] & \NCSym^* \arrow[r,"\mathcal U"] \arrow[d,"\Nplus"]
	& \QSym \arrow[r,"\mathrm{ex}"] \arrow[d,"\Qplus"] & \Q[x] \arrow[d,"I"] \\
	\Hck \arrow[r,"\cR^*"'] & \NCSym^* \arrow[r,"\mathcal U"'] & \QSym \arrow[r,"\mathrm{ex}"'] & \Q[x]
\end{tikzcd}
    \caption{The horizontal maps are morphisms of Hopf algebras, and the vertical maps are $1$-cocycles. Here $\mathrm{ex}$ is the exponential specialization and $I$ is integration. Every square commutes, and $\RQSym=\cR^*(\Hck)$ is an isomorphic copy of $\QSym$ inside $\NCSym^*$. Along the top row, a forest $F$ of order $n$ is sent to the dual record symmetric function $\cR^*_F$, then to the weak order quasisymmetric function $\Gamma(F)$, and then to $x^n/\prod_v|\sub(v)|$, the hook length formula. }
    \label{fig:comm_diagram}  
\end{figure}

Through the classical duality between $\QSym$ and the noncommutative symmetric functions $\NSym$, the numbers of peelings are the pairings of $\Gamma(F)$ with products of noncommutative power sums, and the other classical bases of $\NSym$ count chains of trunks with additional conditions (Theorem~\ref{thm:peeling}). 

Grafting can be undone. The \dfn{ungrafting derivation}  $D$ of $\NCSym^*$ keeps only the dual power sums having $\{1\}$ as a block, deletes that block, and lowers the remaining labels by one. It is a left inverse of $\Nplus$ (Theorem~\ref{thm:NCSYMD_universal}),  $D(\cR^*_{\Bp(\overline G)})=\cR^*_{\overline G}$ (Proposition~\ref{prop:unplant}), and satisfies Leibniz's rule (Lemma~\ref{lem:derivation}).

\begin{introthm}[Theorem~\ref{thm:complete_invariant}]\label{thmC}
	The record symmetric function is a complete invariant of rooted forests.
\end{introthm}

Its proof rests on three facts: the dual record symmetric function of a disjoint union is the shuffle product of those of its component trees (Proposition~\ref{prop:mult}), the dual record symmetric function of a tree is irreducible (Corollary~\ref{cor:irred}), and the ungrafting derivation recovers the dual record symmetric function of the forest below the root of a tree (Proposition~\ref{prop:unplant}).

The framework has an unexpected consequence. Since $\mathcal U$ maps $\RQSym$ isomorphically onto $\QSym$ and sends $\cR^*_F$ to $\Gamma(F)$, the record symmetric function and the weak order quasisymmetric function distinguish the same forests. So Theorem~\ref{thmC} is equivalent to the case of forests of a theorem of Hasebe and Tsujie~\cite[Theorem~5.1]{HT17}, of which it gives a new proof (Corollary~\ref{cor:HT}).

We round off these results by computing the antipode, an essential ingredient of any Hopf algebra. On a dual record symmetric function, it takes the form of a signed sum, free of cancellations, over the ways of cutting the rooted forest into labeled pieces, each a single bonsai tree whose largest label is smaller than that of the piece above it (Proposition~\ref{prop:antipode}).

Defining the record symmetric function  in $\NCSym$ rather than its dual has merits of its own. First, $\cR_F$ is a generating function: it counts the labelings of $F$ together with the colorings of its vertices that are constant on bonsai trees (the opposite of the proper colorings behind the chromatic symmetric function~\cite{Sta95,GS01}). Second, it has interesting specializations, like the commutative record symmetric function described below, or the generating function $\sum_Lt^{\mathrm{rec}(L)}$ of the number of records of $F$. Third, the expansions of $\cR_F$ in the power sums (Theorem~\ref{thm:uniform}), the complete homogeneous basis (Lemma~\ref{lem:hcoef} and Theorem~\ref{thm:hpos}), and the basis $\mathbf x$ (Theorem~\ref{thm:x}) reveal  the combinatorics of the underlying unlabeled  rooted forest.

Let $\Sym$ be the classical Hopf algebra of symmetric functions in commuting variables. Letting the variables commute defines a projection $\chi\colon\NCSym\to\Sym$ studied in \cite{RS06}. Let $F$ be a rooted forest  of order $n$. The \dfn{commutative record symmetric function} $\coR_F$  is defined as $\coR_F=\chi(\cR_F)/n!$.

 Dividing by $n!$ makes $\coR_F$ multiplicative, and gives it a probabilistic meaning. For a uniformly random labeling $L$ of $F$, the coefficient of $p_\lambda$ in $\coR_F$ is the probability that the bonsai trees of $(F,L)$ have sizes $\lambda$. Writing $N_m$ for the number of bonsai trees of order $m$, this says that
\[
	\coR_F=\sum_{k_1,\dots,k_n}\Pr\big(N_1=k_1,\dots,N_n=k_n\big)\,p_1^{k_1}\cdots p_n^{k_n} = 
	\mathbb E\big[p_1^{N_1}\cdots p_n^{N_n}\big].
\]
 Its specialization at $p_i=t$ is the probability generating function of the number of records $N_1+\dots+N_n$ (Proposition~\ref{prop:special}), whose expected value and variance have explicit formulas in terms of the depths of the vertices and the numbers of common ancestors of pairs of vertices (\cite[Lemma~4.3]{Jan06}). Since the factorization of $\coR_F$ into irreducibles in $\Q[p_1,p_2,\dots]$ is the product of the commutative record symmetric functions of the component trees (Theorem~\ref{thm:symfactor}),  $\coR$ distinguishes all rooted forests if and only if it distinguishes all rooted trees (Corollary~\ref{thm:reduction}).

The commutative record symmetric function forgets which labels are small and which are large, and with it the Hopf structure: the map $F\mapsto\coR_F$ is not a morphism of coalgebras (Remark~\ref{rem:notcoalgebra}), and grafting does not descend to commuting variables (Remark~\ref{rem:whynot}). What it keeps is best seen by viewing $\coR_F$ as a polynomial in $p_1,\dots,p_n$. Its derivatives at the point $p_1=\dots=p_n=1$ are the factorial moments of $N_1,\dots,N_n$, starting with the means $\mathbb E[N_m]$ as first derivatives, and its restriction to the diagonal $p_1=\dots=p_n=t$ is the generating function of the number of records. We conjecture that this information determines the forest, and that two much smaller parts of it already do.

\begin{conj*}[Conjectures~\ref{conj:sym}, \ref{conj:cumulant-hooks} and~\ref{conj:records}]
	A rooted forest is determined, up to isomorphism, by
	\begin{enumerate}[label=(\alph*)]
		\item the joint distribution of $N_1,\dots,N_n$, that is, by $\coR_F$;
		\item if it is a tree, the expected numbers $\mathbb E[N_1],\dots,\mathbb E[N_n]$, that is, by the gradient of $\coR_F$ at $p_1=\dots=p_n=1$, or by the hook coefficients of $\coR_F$ in the cumulant basis (Definition~\ref{def:cummulants}), which are related to them by a triangular change of variables;
		\item the distribution of the number of records $N_1+\dots+N_n$, that is, by the restriction of $\coR_F$ to the diagonal, or by the polynomial $\sum_Lt^{\mathrm{rec}(L)}$.
	\end{enumerate}
\end{conj*}

Parts~(b) and~(c) each imply~(a), but neither is known to imply the other. The gradient sees each $N_m$, but only through its mean, while the diagonal sees all the moments of the number of records, but not how it splits by order. The two share only the value $1$ at the point $p_1=\dots=p_n=1$ and the derivative along the diagonal there, which is the mean number of records.

Since the hook coefficients are easier to compute than the whole of $\coR_F$, we could check~(a) and~(b) for all trees with at most $26$ vertices, and we checked~(c) for all rooted trees with at most $28$ vertices and all forests with at most $27$ vertices. Part~(b) fails for forests (Remark~\ref{rem:forests}). These conjectures continue a line of questions that goes back to Stanley, who asked whether the chromatic symmetric function distinguishes trees~\cite{Sta95,MMW08}. Rooted trees are known to be distinguished by their order quasisymmetric functions~\cite{HT17}, and by a rooted chromatic symmetric function, even specialized to one variable~\cite{LW22}, which is the model for part~(c), where a single polynomial in one variable appears to determine a rooted forest.   

Positivity in other bases of $\NCSym$ reveals more structure, both in $\NCSym$ and $\Sym$. We show that the record symmetric function of a path of order $n$ is the complete homogeneous function $\bh_{[n]}$ of~\cite{RS06} (Proposition~\ref{prop:path}), and $\cR_F$ is $\bh$-positive exactly when $F$ is a forest of paths, which is also when $\coR_F$ is $h$-positive (Theorem~\ref{thm:hpos}).

There exists a less known basis $\mathbf x$, introduced by Bergeron, Hohlweg, Rosas and Zabrocki~\cite{BHRZ} as the classes of the simple modules of the semigroup algebras of the partition lattices. It is given by $\bp_\pi=\sum_{\sigma\le\pi}\mathbf x_\sigma$, where set partitions are ordered by refinement. We show that letting the variables commute sends $\mathbf x_\sigma$ to a product $\kappa_{\lambda(\sigma)}$ of classical cumulants, where $\lambda(\sigma)$ lists the block sizes of $\sigma$, in which the power sums play the role of moments (Proposition~\ref{prop:lift}). Therefore, the basis $\mathbf x$ lifts the classical cumulants to $\NCSym$.

\begin{introthm}[Theorems~\ref{thm:x} and~\ref{thm:signedcum}, Corollary~\ref{cor:co}]\label{thmD}
	The coefficient of $\mathbf x_\sigma$ in $\cR_F$ is the number of labelings of $F$ in which every block of $\sigma$ lies in a single bonsai tree. Therefore, $\coR_F$ is a nonnegative combination of products of cumulants.

\end{introthm}

In particular, the coefficient of $\kappa_{(k,1^{n-k})}$ in $\coR_F$, for $2\le k\le n$, is
	$
		\sum_{|S|=k}\frac{\big|\bigcap_{v\in S}A(v)\big|}{\big|\bigcup_{v\in S}A(v)\big|},
	$
	where $S$ runs over the sets of $k$ vertices of $F$, and $A(v)$ is the set formed by $v$ and its ancestors. 

The positivity of the record symmetric function in the basis $\mathbf x$ drew our attention to the cumulants themselves, as symmetric functions, and to their signs. We show that the coefficients of $(-1)^{n-1}\kappa_n$ in the elementary basis are given by the overlap graphs of arcs on a circle, or by acyclic orientations of these graphs (Theorem~\ref{thm:signedcum} and Corollary~\ref{cor:orientations}), and this positivity lifts to the basis $\mathbf x$ of $\NCSym$ (Corollary~\ref{cor:xepos}). However, the same question for the commutative record symmetric function has a very different answer, since the Schur-positivity of $\coR_F$ becomes rare as the order grows (Section~\ref{sec:final}).

The paper is organized as follows. Section~\ref{sec:prelim} introduces basic definitions and notations. Section~\ref{sec:records} introduces the record symmetric function, relates it to peelings, and proves, using the Hopf structure of $\NCSym^*$, that it is a complete invariant. Section~\ref{sec:CK} brings in the Connes--Kreimer algebra, and studies the record map, its uniqueness and its antipode. Section~\ref{sec:image} studies the image $\RQSym$ of the record map, and relates it to the weak order quasisymmetric function, to $\NSym$ and to the hook length formula. Section~\ref{sec:sym} turns to commuting variables, with the factorization of the commutative record symmetric function, its specializations and our conjectures. Section~\ref{sec:positivity} studies positivity, in the complete homogeneous basis, in the basis $\mathbf x$ and the cumulants, and for the cumulants themselves. Section~\ref{sec:final} ends with final comments and open questions.


\section{Preliminaries}
\label{sec:prelim}

All trees in this paper are rooted, and all forests are forests of rooted trees, possibly empty, so we use the adjective rooted only for emphasis. The \dfn{order} of a forest is the number of its vertices. A \dfn{forest} $F$, without adjective, is an acyclic graph with a distinguished vertex in each component, its root. We  write  $V(F)$ for its  vertex set.  A \dfn{labeled forest} $(F,L)$ is a pair consisting of a forest $F$, and a \dfn{labeling} $L$ of $F$: a bijection $L\colon V(F)\to[n]$, where $n$ is the order of $F$.

The \dfn{ancestors} of a vertex $v$ of a  forest are the other vertices on the path from $v$ to the root of its component tree. The \dfn{descendants} of $v$ are the vertices for which $v$ is an ancestor. Its \dfn{parent} is the adjacent ancestor, and its \dfn{children} are the vertices whose parent is $v$. We write \dfn{$\sub(v)$} for the \dfn{descendant subtree} rooted at $v$, consisting of $v$ and all of its descendants.
The \dfn{depth} of $v$, denoted by $d(v)$, is the number of ancestors of $v$ plus one. An \dfn{isomorphism of rooted forests} is a bijection between their vertex sets that preserves the parent relation, and hence the roots. An \dfn{unlabeled forest} is an isomorphism class of rooted forests.  Since isomorphisms preserve parents, they also preserve children, ancestors and descendants, so we use these notions for unlabeled forests through any representative. In the connected case, we speak of trees, labeled trees and unlabeled trees.

 A \dfn{set partition} of a finite set $S$ is a set of nonempty, pairwise disjoint subsets of $S$, called its \dfn{blocks}, whose union is $S$. The set partitions of $[n]$ form the \dfn{lattice} $\Pi_n$, ordered by \dfn{refinement}: $\sigma\le\pi$ when every block of $\sigma$ lies in a block of $\pi$. As usual, $\Pi_0=\{\emptyset\}$. After Foata, we list the blocks of a set partition in decreasing order of their largest elements. For instance, $235|14=\{\{2,3,5\},\{1,4\}\}$.

 A vertex $v$ of a labeled forest $(F,L)$ is a \dfn{record} when $L(v)>L(u)$ for every ancestor $u$ of $v$. In particular, every root is a record. If we delete each edge joining a record to its parent, the resulting connected components are referred to as  the \dfn{bonsai trees} of $(F,L)$, and their label sets form a set partition known as the \dfn{record partition} $\pi_F(L)$ of $[n]$.
 Along a path from a root, records are the successive maxima, so the root of each bonsai tree carries its largest label. When the labeling $L$ is clear from the context, we omit it and speak of the records and bonsai trees of $F$.

\begin{ex}
\label{ex:record_partition}
The  labeled  forest of Figure \ref{Fig:record_partition} has records  $5$, $7$, $8$ and $9$. In the middle, edges joining non-root records to their parents are deleted, and the resulting bonsai trees are shown at the right.
Its record partition  is  $9 | 8 | 1367 | 245$. 
\begin{figure}[h!]
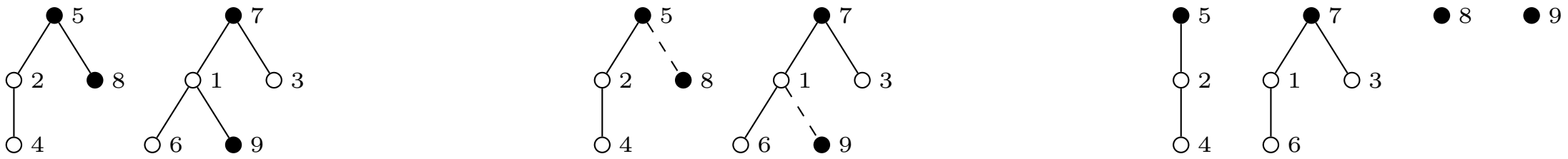

  \centering

  \begin{subfigure}{0.28\textwidth}
    \centering
    \normalfont
    \RunningExampleTree
 
    \label{Fig:running_example}
  \end{subfigure}
  \qquad
  \begin{subfigure}{0.28\textwidth}
    \centering
    \RecordEdgesDeletion
 
    \label{Fig:record_edges_deletion}
  \end{subfigure}
  \qquad
  \begin{subfigure}{0.32\textwidth}
    \centering
    \BonsaiSequence
 
    \label{Fig:record_attachment_seq}
  \end{subfigure}
\caption{Records are indicated in black. The record partition of the labeled forest in the figure is  $9 | 8 | 1367 | 245$.}

\label{Fig:record_partition}
\end{figure}
\end{ex}

Symmetric functions in noncommuting variables were introduced by Wolf~\cite{Wol36}, who proved an analogue of the fundamental theorem of symmetric functions in this setting. Rosas and
Sagan~\cite{RS06} revisited them, and defined analogues of the classical bases, monomial, power sum, elementary and complete homogeneous, together with the changes of basis between them. Bergeron, Reutenauer, Rosas and Zabrocki~\cite{BRRZ} 
made them into a Hopf algebra, that we denote by $\NCSym$. 

Let $x_1,x_2,\dots$ be noncommuting variables. The elements of $\NCSym$  are the formal power series of bounded degree in these variables that are invariant under all permutations of the variables. A word $x_{i_1}\cdots x_{i_n}$ determines the set partition of $[n]$ whose blocks are the sets of positions carrying the same variable. For $\pi\in\Pi_n$, the \dfn{monomial symmetric function} $\mathbf m_\pi$ is the sum of the words with set partition $\pi$. These elements form a basis of the homogeneous component $\NCSym_n$ of degree $n$. The \dfn{power sum} $\bp_\pi$ is the sum of the words whose set partition is coarser than or equal to $\pi$, that is
$\bp_\pi=\sum_{\sigma\ge\pi}\mathbf m_\sigma$, and by M\"obius inversion the power sums form another basis of $\NCSym_n$. For example,
$
	\bp_{13|2}= {\mathbf m}_{13|2} + {\mathbf m}_{123}=\sum_{i,j\ge1}x_ix_jx_i.
$


\section{The record symmetric function, and its dual}\label{sec:records}

We introduce the record symmetric function, count its labelings by peelings (Theorem~\ref{thm:uniform}), and show, through the Hopf structure of $\NCSym^*$, that it is a complete invariant of rooted forests (Theorem~\ref{thm:complete_invariant}).


\begin{defn}\label{def:R}
	The \dfn{record symmetric function} of a forest $F$ of order $n$  is defined as
	\[
		\cR_F=\sum_L\bp_{\pi_F(L)}\in\NCSym_n,
	\]
	where $L$ runs over the $n!$ labelings of $F$. By convention, $\cR_\emptyset=1$.
\end{defn}

Since isomorphisms preserve records, $\cR_F$ depends only on the isomorphism class of $F$, and it is well-defined for unlabeled forests.

\begin{ex}\label{ex:four}
The four unlabeled  forests of order three and their record symmetric functions: 
	\begin{align*}
		&\cR_{\Ithreeforest}     =6 \ \bp_{3|2|1},    \qquad    
		&&\cR_{\PtwoPoneforest}  =3\bp_{3|2|1}+\bp_{3|12}+\bp_{13|2}+\bp_{23|1},           \\
		&\cR_ {\Ytree}         =2\bp_{3|2|1}+2\bp_{3|12}+2\bp_{123},                   \qquad
		&&\cR_{\Pthreetree}     =\bp_{3|2|1}+\bp_{3|12}+\bp_{13|2}+\bp_{23|1}+2\bp_{123}.
	\end{align*}

\end{ex}

The \dfn{complete homogeneous basis} $(\bh_\pi)$ of $\NCSym$~\cite{RS06} is a noncommutative analogue of the complete homogeneous symmetric functions. Its expansion in the power sums is
\begin{equation}\label{eq:h-basis}
	\bh_\pi=\sum_{\sigma\le\pi}|\mu(\hat0,\sigma)|\,\bp_\sigma,
	\qquad
	|\mu(\hat0,\sigma)|=\prod_{B\in\sigma}(|B|-1)!,
\end{equation}
where $\le$ and $\mu$ are the order and the M\"obius function of the lattice $\Pi_n$ of set partitions.

\begin{prop}\label{prop:path}
	If $P_n$ is a rooted path of order $n$, rooted at an endpoint, then
	\[
		\cR_{P_n}=\sum_{\sigma\in\Pi_n}\prod_{B\in\sigma}(|B|-1)!\,\bp_\sigma
		=\bh_{[n]}.
	\]
\end{prop}

\begin{proof}
Consider a labeling $L$ of $P_n$. Reading the labels of $(P_n,L)$  from the root, we obtain a permutation.  The  bonsai trees of $(P_n,L)$ are the factors obtained by cutting before each left-to-right maximum. By Foata's fundamental transformation~\cite{Foa65}, these factors are the cycles of a permutation, each written with its maximum first and the cycles ordered by increasing maxima. A block $B$ can be written as such a cycle in $(|B|-1)!$ ways. Thus $\sigma$ occurs with coefficient $\prod_B(|B|-1)!$, and~\eqref{eq:h-basis} gives the second equality.
\end{proof}

Let  $\sigma = B_1 | B_2|\cdots|B_k$ be a set partition with its blocks written in decreasing order of their largest elements. The  \dfn{Foata composition} of $\sigma$ is defined as $\Foata(\sigma)=(|B_1|,\dots,|B_k|)$. For instance, $\Foata(7|2346|15)=(1,4,2)$ and $\Foata(1237|6|45)=(4,1,2)$.

\begin{figure}[h!]
\centering
\forestset{
  tr/.style={fill=black},
  out/.style={draw=gray!60,edge={gray!60},label={[text=gray]right:#1}},
  outcut/.style={draw=gray!60,edge={dashed,black!60},label={[text=gray]right:#1}},
  pc/.style={draw=#1,edge={#1,line width=0.45pt}},
  pr/.style={draw=#1,fill=#1},
  cutedge/.style={edge={dashed,black!60}},
}
\begin{tabular}{c@{\hspace{16mm}}c}
\scalebox{0.75}{\begin{forest}lr,for tree={s sep=6mm}
[,phantom,s sep=12mm
  [,l=$a$,tr,baseline
    [,l=$b$,tr [,l=$c$,tr]]
    [,outcut=$d$ [,out=$e$] [,out=$f$] [,out=$g$]]]
  [,l=$h$,tr [,l=$i$,tr]]
]\end{forest}}
&
\scalebox{0.75}{\begin{forest}lr,for tree={s sep=6mm}
[,phantom,s sep=12mm
  [,l=$a$,pr=black,baseline
    [,l=$b$,pr=pblue,cutedge [,l=$c$,pc=pblue]]
    [,l=$d$,pr=lrred,cutedge [,l=$e$,pc=lrred] [,l=$f$,pc=lrred] [,l=$g$,pc=lrred]]]
  [,l=$h$,pr=pgreen [,l=$i$,pc=pgreen]]
]\end{forest}}
\end{tabular}
\caption{Left, the trunk $\{a,b,c,h,i\}$ of a forest, in black, which is not connected. Right, the peeling
$\emptyset \subsetneq\{a\}\subsetneq\{a,b,c\}\subsetneq\{a,b,c,h,i\}\subsetneq V(F)$ with its pieces in different colors. }

\label{fig:peeling}
\end{figure}
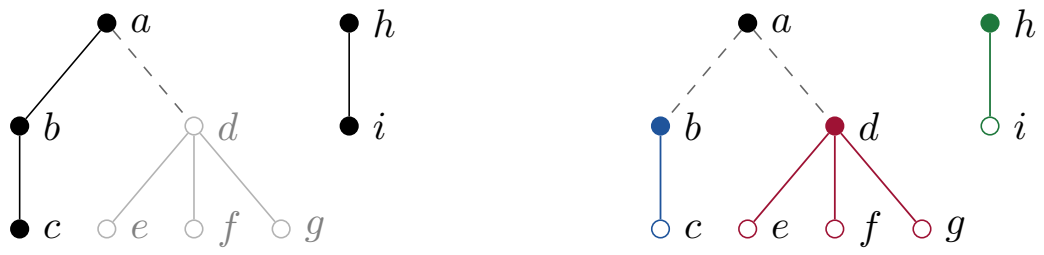

\begin{defn}
  \label{def:peeling}
\label{def:truck_ancestor_closed}  
We regard a (rooted) forest $F$ as a \dfn{poset}, in which $u\le v$ when $u$ lies on the path from $v$ to its root. A \dfn{trunk}  of $F$ is an order ideal of this poset, identified with the forest it induces. The \dfn{admissible cut} of a trunk $A$ is the set of edges of $F$ that join a vertex of $A$ to a vertex outside $A$. Each of these edges joins a vertex of $A$ to one of its children, and no path from a vertex to its root contains two of them, since the descendants of a vertex outside $A$ lie outside $A$. 

Deleting the edges of the admissible cut separates $F$ into the forest induced by $A$ and the forest $F\setminus A$ induced by the other vertices, the \dfn{pruned forest} of $A$. 
For a tree, this gives a bijection between the nonempty trunks and the admissible cuts of Connes and Kreimer~\cite{CK98}, the sets of edges such that every path from a vertex to the root contains at most one of them. The trunk is recovered as the set of vertices whose path to the root contains no edge of the cut.

A \dfn{peeling} of $F$ is a chain of trunks $\emptyset=A_0\subsetneq A_1\subsetneq\dots\subsetneq A_k=V(F)$ such that each difference $A_i\setminus A_{i-1}$, with the edges of $F$ between its vertices, is a tree, called a \dfn{piece} of the peeling. For a composition $c=(c_1,\dots,c_k)$, let \dfn{$\peel_c(F)$} be the number of peelings of $F$ whose pieces have $c_1,c_2,\dots,c_k$ vertices, in this order (Figure~\ref{fig:peeling}).
\end{defn}

\begin{thm}
\label{thm:uniform}
Let $F$ be a forest of order $n$, and let $\sigma$ be a set partition of $[n]$ with Foata composition $c=(c_1,\dots,c_k)$. The number of labelings of $F$ with
	record partition $\sigma$ is
	\[
		(c_1-1)!\cdots(c_k-1)!\;\peel_{(c_k,\dots,c_1)}(F).
	\]

\end{thm}

\begin{proof}
	Let $B_1,\dots,B_k$ be the blocks of $\sigma$, with maxima $m_1>\dots>m_k$, so that $|B_i|=c_i$. Given a labeling $L$ with record partition $\sigma$, the sets $A_j=L^{-1}(B_k\cup\dots\cup B_{k-j+1})$ form a peeling of $F$, with pieces $L^{-1}(B_k),\dots,L^{-1}(B_1)$. Indeed, each $L^{-1}(B_i)$ is a bonsai tree, whose root carries $m_i$, and the ancestors of its vertices that lie outside it belong to bonsai trees with smaller maxima, hence to earlier pieces.
  Conversely, take a peeling into trees with $c_k,\dots,c_1$ vertices, and label its $(k-i+1)$-th piece, which has $c_i$ vertices, by $B_i$, putting $m_i$ on its root and the other labels of $B_i$ anywhere else, in $(c_i-1)!$ ways. The root of each piece is then a record, since its ancestors lie in earlier pieces, whose labels are smaller than $m_i$, and the other vertices of the piece are not records, since the root of the piece is an ancestor with a larger label. So the bonsai trees are the pieces, and the record partition is $\sigma$. The two constructions are inverse to each other.
\end{proof}

\begin{figure}[h!]
\centering
\newcommand{\Ts}[1]{\scalebox{0.75}{\begin{forest}lr,for tree={s sep=6mm} #1\end{forest}}}
\begin{tabular}{c@{\hspace{5mm}}c@{\hspace{5mm}}c@{\hspace{5mm}}c@{\hspace{5mm}}c}
\Ts{[,phantom,s sep=12mm
  [,l=3,rec,baseline [,l=5,rec [,l=1]] [,l=9,subtop [,l=2,sub] [,l=7,sub] [,l=8,sub]]]
  [,l=6,rec [,l=4]]
]}
& \raisebox{-4mm}{$\xmapsto{\quad}$}
& \Ts{[,phantom [,l=3,rec,baseline [,l=5,rec [,l=1]]] [,l=6,rec [,l=4]]]}
& \raisebox{-4mm}{$+$}
& \Ts{[,phantom [,l=9,subtop,baseline [,l=2,sub] [,l=7,sub] [,l=8,sub]]]}
\\
\rule{0pt}{4.5mm}\small $2789\,|\,46\,|\,15\,|\,3$ & & \small $46\,|\,15\,|\,3$ & & \small $\{2,7,8,9\}$
\end{tabular}
\caption{The pruning recursion. In the labeled forest on the left, the largest label $9$ sits on a vertex $v$, whose bonsai tree is $\sub(v)$, with labels $\{2,7,8,9\}$. The forest $F\setminus\sub(v)$ has record partition $46\,|\,15\,|\,3$, the transport of $35\,|\,14\,|\,2$.}
\label{fig:prune}
\end{figure}
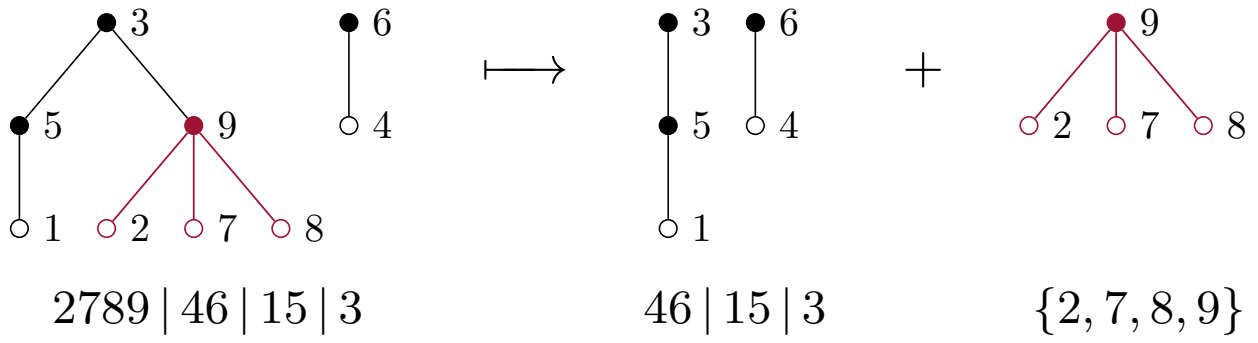

\begin{cor}[Pruning recursion]\label{cor:recurrence}
	For every composition $c=(c_1,\dots,c_k)$ of $n$,
	\[
		\peel_{(c_k,\dots,c_1)}(F)=\sum_{|\sub(v)|=c_1}\peel_{(c_k,\dots,c_2)}\big(F\setminus\sub(v)\big),
	\]
	the sum over the vertices $v$ of $F$ whose subtree has $c_1$ vertices, with $\peel_\emptyset(\emptyset)=1$. 
\end{cor}

\begin{proof}
	The last piece of a peeling contains the descendants of each of its vertices, so if it is a tree, it is the subtree of
	its root $v$, and removing it leaves a peeling of $F\setminus\sub(v)$ into trees. Conversely, $F\setminus\sub(v)$ is a trunk of $F$, so adding
	$\sub(v)$ to a peeling of $F\setminus\sub(v)$ gives a peeling of $F$. 
\end{proof}

\begin{defn}
 \label{def:record_power_sum}   
The \dfn{record power sum} indexed by composition $c$ is the element
$
	\mathbf P_c=\sum_{\Foata(\sigma)=c}\bp_\sigma
$
of $\NCSym$, where we sum over the set partitions with Foata composition $c$.
\end{defn}

The record power sums are linearly independent, since they are sums over pairwise disjoint, nonempty sets of power sums, and the power sums form a basis of $\NCSym$. 

\begin{cor}\label{cor:expansion}
	Let $F$ be a rooted forest of order $n$. Then
	\[
		\cR_F=\sum_{c}
        (c_1-1)!\cdots(c_k-1)!\;\peel_{(c_k,\dots,c_1)}(F)\;\mathbf P_c,
	\]
	the sum over the compositions $c=(c_1,\dots,c_k)$ of $n$.
\end{cor}

\begin{proof}
	By Theorem~\ref{thm:uniform}, the coefficient of $\bp_\sigma$ in $\cR_F$ is $(c_1-1)!\cdots(c_k-1)!\,\peel_{(c_k,\dots,c_1)}(F)$, where $c$ is the
	Foata composition of $\sigma$. Grouping the set partitions by their Foata composition gives the expansion.
\end{proof}

\begin{cor}\label{cor:peeling}
Two forests have the same record symmetric function if and only if they have the same numbers of peelings. Consequently, by Theorem~\ref{thm:complete_invariant}, the numbers of peelings form a complete invariant of rooted forests.
\end{cor}

\begin{proof}
	By Corollary~\ref{cor:expansion}, the coefficient of $\mathbf P_c$ in $\cR_F$ is $(c_1-1)!\cdots(c_k-1)!\,\peel_{(c_k,\dots,c_1)}(F)$. Since the record power sums are linearly independent, as noted after Definition~\ref{def:record_power_sum}, two forests $F$ and $G$ have the same record symmetric function exactly when these coefficients agree for every composition $c$. The factorials are nonzero, and reversing compositions is a bijection of the compositions of $n$, so this happens exactly when $\peel_c(F)=\peel_c(G)$ for every composition $c$. The second statement then follows from Theorem~\ref{thm:complete_invariant}.
\end{proof}

 In Sections~\ref{sec:sym} and~\ref{sec:positivity}, we study the expansion of $\cR_F$ in other bases of $\NCSym$, its image in commuting variables, which, divided by $n!$, is a probability generating function, as well as other interesting specializations. But first, we turn our attention to the graded dual of $\NCSym$, whose product and coproduct mirror the combinatorics of records.


\subsection{The Hopf algebra structure of $\NCSym^*$}\label{sec:dual_NCSym}

The power sums $\bp_\pi$, for $\pi\in\Pi_n$, form a basis of $\NCSym_n$, and we write $(\bp^*_\pi)$ for the dual basis of the dual space $\NCSym_n^*$, so that 
$\bp^*_\pi(\bp_\sigma)=\delta_{\pi\sigma}$. 

The \dfn{dual map}  $\NCSym\to\NCSym^*=\bigoplus_{n\ge0}\NCSym_n^*$ is the linear isomorphism that sends $\bp_\pi$ to $\bp^*_\pi$. Since the homogeneous components of $\NCSym$ are finite dimensional, its graded dual $\NCSym^*$ is a graded connected Hopf algebra~\cite{BHRZ,BZ}, which we now describe.

   If $\pi$ is a set partition of a finite ordered set, its \dfn{standardization} $\std(\pi)$ replaces the $i$-th smallest element by $i$. For example, $\std(28 | 5) = 13 | 2$. On the other hand, for $\tau\in\Pi_m$ and $S=\{s_1, \dots, s_m\}_\le$, the \dfn{transport} $\tau^S$ replaces $i$ by $s_i$. Thus $(13|2)^{\{2,5,8\}}=28|5$.  
 
The product on $\NCSym^*$ is the \dfn{shuffle product}. If $\sigma\in\Pi_a$ and $\tau\in\Pi_b$, then
\begin{equation}\label{eq:shuffle}
	\bp_\sigma^*\shuffle\bp_\tau^*
	=\sum_{\substack{S\subseteq[a+b]\\|S|=a}}
	\bp_{\sigma^S\cup\tau^{S^c}}^*.
\end{equation}
For example, $\bp^*_{12}\shuffle\bp^*_1=\bp^*_{3|12}+\bp^*_{13|2}+\bp^*_{23|1}.$
A set partition $\pi\in\Pi_n$ \dfn{breaks at $k$} if no block meets both $[k]$ and its complement. For example, $4|13|2$, with blocks $\{1,3\}$, $\{2\}$ and $\{4\}$, breaks at $0$, $3$ and $4$, but not at $1$ or $2$. The \dfn{coproduct} of $\NCSym^*$ is defined by
\begin{equation}\label{eq:dual-coproduct}
	\Delta\bp^*_\pi=\sum_{\pi\text{ breaks at }k}\bp^*_{\pi|_{[k]}}\otimes\bp^*_{\std(\pi|_{[n]\setminus[k]})},
\end{equation}
including $k=0$ and $k=n$. In the bar notation, the part of $\pi$ below a break is written on the right, so that, for  example, $4|13|2$ breaks at $0$, $3$ and $4$, thus
	$
		\Delta\,\bp^*_{4|13|2}=1\otimes\bp^*_{4|13|2}+\bp^*_{13|2}\otimes\bp^*_1+\bp^*_{4|13|2}\otimes1.
$

The \dfn{unit}  is $\bp^*_\emptyset$, and the \dfn{counit} is the projection onto the component of degree zero, spanned by $1$. Moreover,  $\NCSym^*$ is a graded commutative Hopf algebra \cite{BZ}. 

We introduce the \dfn{ungrafting derivation $D$} as the linear operator on $\NCSym^*$ given by
$D\,\bp^*_\pi= \bp^*_{\pi'} $ when $\pi$ contains $\{1\}$, and $\pi'$ is obtained from $\pi$ by deleting it and standardizing, and 0 otherwise.
Thus, $D(1)=0$, $D\,\bp^*_{24|3|1}=\bp^*_{13|2}$, and $D\,\bp^*_{3|12}=0$. Since $\pi$ breaks at 1 exactly when $\{1\}$ is a block of $\pi$, the component of bidegree $(1,n-1)$ of $\Delta P$ is $\bp^*_1\otimes D(P)$ for every $P$ homogeneous of degree $n$.

\begin{lem}\label{lem:derivation}
	The ungrafting is a derivation of the shuffle product. Explicitly,  for all $P,Q\in\NCSym^*$,
	$
		D(P\shuffle Q)=D(P)\shuffle Q+P\shuffle D(Q).
	$
\end{lem}

\begin{proof}
By linearity, we may take $P=\bp^*_\sigma$ and $Q=\bp^*_\tau$, with $\sigma\in\Pi_a$ and $\tau\in\Pi_b$, and $a,b\ge1$, since $D(1)=0$. By the definition, $\bp^*_\sigma\shuffle\bp^*_\tau$ is the sum of $\bp^*_{\sigma^S\cup\tau^{S^c}}$ over the subsets $S\subseteq[a+b]$ with $a$ elements. Since transport preserves the order of the labels, the label $1$ comes from $\sigma$ when $1\in S$, and from $\tau$ otherwise. So the term indexed by $S$ survives $D$ exactly when either $1\in S$ and $\{1\}$ is a block of $\sigma$, or $1\notin S$ and $\{1\}$ is a block of $\tau$.

In the first case, deleting the block $\{1\}$ and standardizing turns $\sigma^S\cup\tau^{S^c}$ into $\sigma'^{S'}\cup\tau^{S'^c}$, where $D(\bp^*_\sigma)=\bp^*_{\sigma'}$, and $S'$ is the image of $S\setminus\{1\}$ under the standardization of $[a+b]\setminus\{1\}$. Since $S\mapsto S'$ is a bijection onto the subsets of $[a+b-1]$ with $a-1$ elements, these terms add up to $D(\bp^*_\sigma)\shuffle\bp^*_\tau$, which is $0$ when $\{1\}$ is not a block of $\sigma$. In the same way, the terms of the second case add up to $\bp^*_\sigma\shuffle D(\bp^*_\tau)$.

\end{proof}

\begin{prop}[{\cite{BZ}, \cite[Theorem~7.5]{MM65}}]\label{lem:bialg}\label{cor:ufd}
	The algebra $(\NCSym^*,\shuffle)$ is a polynomial algebra over $\Q$ on homogeneous generators, hence a unique factorization domain.
\end{prop}

\subsection{The dual record symmetric function}

Applying the dual map to $\cR_F$ allows us to introduce  the \dfn{dual record symmetric function} $\cR_F^*$ as
$
	\cR_F^*=\sum_L\bp_{\pi_F(L)}^*,
$
where we sum over all labelings $L$ of $F$. Like $\cR_F$, it depends on the underlying unlabeled forest. Similarly, the \dfn{dual record power sum} $\mathbf P^*_c$ is  the sum of the $\bp^*_\sigma$ over the set partitions $\sigma$ with Foata composition $c$.  Applying the dual map to Corollary~\ref{cor:expansion}, for every forest $F$ of order $n$, we obtain that
\begin{equation}\label{eq:dual-expansion}
	\cR^*_F=\sum_c(c_1-1)!\cdots(c_k-1)!\;\peel_{(c_k,\dots,c_1)}(F)\;\mathbf P^*_c,
\end{equation}
the sum over the compositions $c=(c_1,\dots,c_k)$ of $n$. The dual record power sums are linearly independent.
\begin{prop}\label{prop:mult}
	Let $F_1$ and $F_2$ be forests, and let $F_1F_2$ be their disjoint union. Then,
	$
		\cR_{F_1F_2}^*=\cR_{F_1}^*\shuffle\cR_{F_2}^*.
	$
\end{prop}

\begin{proof}
	Records and bonsai trees are computed within each component, and depend only on the relative order of its labels. A labeling of $F_1F_2$ is a choice of the label set $S$ for $F_1$, together with standardized labelings of $F_1$ and $F_2$. Their record partitions are transported to $S$ and $S^c$, exactly as in~\eqref{eq:shuffle}.
\end{proof}

\begin{thm}
\label{thm:hopf}
	For every rooted forest $F$,
	$
		\Delta\cR_F^*=\sum_{A}\cR_A^*\otimes\cR_{F\setminus A}^*,
	$
	the sum over the trunks $A$ of $F$, including $\emptyset$ and $V(F)$.
\end{thm}

\begin{proof}
We claim that $\pi_F(L)$ breaks at $k$ if and only if $A=L^{-1}([k])$ is a trunk. Suppose first that $A$ is a trunk. A bonsai tree whose root has label at most $k$ has all its labels at most $k$. If its root has a label greater than $k$, that root lies outside $A$, and so do all its descendants. So no block meets both $[k]$ and its complement. Conversely, suppose that $\pi_F(L)$ breaks at $k$, and let $v\in A$ be a vertex with a parent $u$. The root $r$ of the bonsai tree of $v$ carries the largest label on the path from $r$ to $v$, and its block lies in $[k]$, since it contains $L(v)\le k$. If $u$ lies in this bonsai tree, then $L(u)\le L(r)\le k$, and otherwise $v=r$ is a record, so $L(u)<L(v)\le k$. In both cases $u\in A$, so $A$ is a trunk.
 
	When $A$ is a trunk, every label outside $A$ is larger than all the labels in $A$, so computing the records of $F\setminus A$ without their former ancestors in $A$ changes nothing, and the bonsai trees of $F$ are those of $A$ and of $F\setminus A$. Restriction and standardization give a bijection between the labelings with $L^{-1}([k])=A$ and the pairs of labelings of $A$ and $F\setminus A$, and summing over $A$ gives the formula.
\end{proof}

\begin{prop}
\label{prop:unplant}
	For every forest $F$,
	$
		D \cR_F^*=\sum_{r\text{ a root of }F}\cR_{F\setminus r}^*.
	$
	In particular, $D \cR_{\Bp(G)}^*=\cR_G^*$ for every forest $G$.
\end{prop}

\begin{proof}
The label $1$ is a record exactly when it sits on a root, which implies that its bonsai tree is a singleton because all its other vertices would have smaller labels.
On the other hand, if $1$ is not on a root, it is not a record and belongs to a block with a larger maximum. Thus, $\{1\}$ is a block if and only if $1$ sits on a root $r$, and in this situation,  deleting $r$ changes no other record or bonsai tree. Deletion and standardization give a bijection with the labelings of $F\setminus r$.
\end{proof}

If $F$ is a forest of order $n$ with $m$ component trees,   the coefficients of $D\,\cR^*_F$ add up to $m\,(n-1)!$. Thus, $\cR_F$ determines the number of roots of $F$, and in particular, if $F$ is a tree.

\begin{cor}\label{cor:irred}
	For every tree $T$ of order $n$, the coefficient of $\bp^*_{[n]}$ in $\cR^*_T$ is $(n-1)!$, and $\cR_T^*$ is irreducible in $(\NCSym^*,\shuffle)$.
\end{cor}

\begin{proof}
Let $\cR^*_T=P\shuffle Q$. Since $\cR^*_T$ is a homogeneous element of a graded domain, both factors are homogeneous. The coefficient of $\bp^*_{[n]}$ in $\cR^*_T$ is $(n-1)!\ne0$, since exactly $(n-1)!$ labelings of $T$ have record partition $[n]$, namely those in which the root carries the label $n$. On the other hand, shuffling two nonempty set partitions keeps the blocks of each, so the shuffle of two homogeneous elements of positive degree has no term $\bp^*_{[n]}$. Hence one of the two factors has degree $0$,  and $\cR^*_T$ is irreducible.
\end{proof}


\subsection{The record symmetric function is a complete invariant}\label{sec:recon}
Using the Hopf algebra structure of $\NCSym^*$, we show that non-isomorphic forests have different record symmetric functions.

\begin{thm}\label{thm:complete_invariant}
	The record symmetric function is a complete invariant of rooted forests.
\end{thm}

\begin{proof}
	Let $F$ and $F'$ be forests with $\cR_F=\cR_{F'}$. The elements $\cR_F$ and $\cR_F^*$ determine one another, so we work in the dual and induct on the number $n$ of vertices. The case $n=0$ is immediate.

	Write $F=T_1\cdots T_m$ and $F'=T'_1\cdots T'_{m'}$ as unions of component trees. By multiplicativity,
	$
		\cR_{T_1}^*\shuffle\cdots\shuffle\cR_{T_m}^*
		=\cR_{T'_1}^*\shuffle\cdots\shuffle\cR_{T'_{m'}}^*.
	$
	Each factor is irreducible by Corollary~\ref{cor:irred}. Unique factorization gives $m=m'$ and, after reordering, $\cR_{T_i}^*=c_i\cR_{T'_i}^*$ for nonzero scalars $c_i$ (both of degree $k_i$). 
    Comparing their single-block coefficients,  
    as in the proof of Corollary~\ref{cor:irred},  gives
	$
		(k_i-1)!=c_i(k_i-1)!,
	$
	so $c_i=1$ for every $i$. Thus, factorization recovers the record symmetric function of the component trees. 
    
	If $m\ge2$, every component has fewer than $n$ vertices. The induction hypothesis shows that $T_i$ and $T'_i$ are isomorphic for all $i$, hence so are $F$ and $F'$. If $m=1$, write $F=\Bp(G)$ and $F'=\Bp(G')$. Ungrafting (Proposition \ref{prop:unplant}) gives
	$
		\cR_G^*=D\cR_F^*=D\cR_{F'}^*=\cR_{G'}^*.
	$
	Both forests have $n-1$ vertices, so $G$ and $G'$ are isomorphic by induction. Grafting back their roots shows that $F$ and $F'$ are isomorphic.
\end{proof}

To recover the unlabeled forest $\overline F$ from $\cR^*_F$, we proceed as follows. If $\cR^*_F=1$, then $\overline F$ is the empty forest. Otherwise, factor $\cR^*_F$ in the polynomial algebra $(\NCSym^*,\shuffle)$, keeping track of multiplicities, and rescale each irreducible factor of degree $k$ so that its coefficient of $\bp^*_{[k]}$ is $(k-1)!$. By Corollary~\ref{cor:irred} and unique factorization (Proposition~\ref{lem:bialg}), the rescaled factors are exactly the dual record symmetric functions of the component trees of $\overline F$, each appearing as often as its unlabeled tree. For each of these unlabeled trees, write it as $\Bp(\overline G)$, where $\overline G$ is the unlabeled forest obtained by removing its root. Then $D\,\cR^*_{\Bp(\overline G)}=\cR^*_{\overline G}$ by Proposition~\ref{prop:unplant}, so the algorithm, applied recursively, recovers $\overline G$, and hence the unlabeled tree $\Bp(\overline G)$. Finally, $\overline F$ is the product in $\Hck$ of these unlabeled trees, with the same multiplicities.
For example, the two trees of order 3 of
Example~\ref{ex:four} have coefficient $2$ on $\bp^*_{123}$, they are normalized, and ungrafting gives
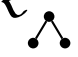
\[
	D\cR_{\Ytree}^*=2\bp_{2|1}^*=\bp_1^*\shuffle\bp_1^*,
	\qquad\qquad
	D\cR_{\Pthreetree}^*=\bp_{12}^*+\bp_{2|1}^*.
\]
The first is the product of two copies of $\bp^*_1$, the dual record symmetric function of a single vertex, so the root
has two children, both leaves. The second is irreducible, the dual record symmetric function of an edge, so the root
has a single child, which has a child of its own. In general, factoring the ungrafting tells how many subtrees hang
from the root, and recursion recovers each of them.


\section{The Connes--Kreimer Hopf algebra of unlabeled rooted  forests }\label{sec:CK}
\label{ssec:CK}

We show that the record map is the unique Hopf morphism from $\Hck$ to $\NCSym^*$ that intertwines the grafting operators $\Bp$ and $\Nplus$ (Theorem~\ref{thm:NCSYMD_universal}). We describe the antipode of $\NCSym^*$ on the dual record symmetric functions as a signed sum without cancellations (Proposition~\ref{prop:antipode}).


\subsection{The Connes--Kreimer Hopf algebra}

The \dfn{Connes--Kreimer Hopf algebra} $\Hck$ is the commutative polynomial algebra over $\Q$ on the unlabeled rooted trees~\cite{Kre98,CK98}.  The \dfn{product} of $\Hck$ is the disjoint union of unlabeled forests. Its monomials are the unlabeled forests, and its unit is the empty forest.
  An isomorphism of rooted forests sends trunks to trunks and pruned forests to pruned forests, so these notions pass to unlabeled forests.
 
 The \dfn{coproduct} of $\Hck$ is given by
$
	\Delta_{CK}\,\overline F=\sum_A\overline A\otimes\overline{F\setminus A},
$
the sum over the trunks $A$ of a representative $F$. 
For example,  
\[
	\Delta_{CK}\,\left(\inlineTree{\inlineYtree}\right)
	= 1\otimes\inlineTree{\inlineYtree}
	+ \inlineTree{\inlinePonetree}\otimes\inlineTree{\inlineItwoforest}
	+ 2\,\inlineTree{\inlinePtwotree}\otimes\inlineTree{\inlinePonetree}
	+ \inlineTree{\inlineYtree}\otimes 1.
\]

The \dfn{grafting operator} $\Bp$ of $\Hck$  is the linear operator that sends an unlabeled forest $\overline F$ to the unlabeled tree $\Bp(\overline F)$ obtained by adding a new root whose children are the roots of $F$. In particular, $\Bp(1)$ is the tree with one vertex, and every unlabeled tree is $\Bp(\overline G)$ for a unique unlabeled forest $\overline G$. The grafting operator  is a \dfn{$1$-cocycle}:
$	\Delta_{CK}\circ\Bp=(\Bp\otimes\mathrm{id})\circ\Delta_{CK}+1\otimes\Bp .
$
Note that Connes and Kreimer place the trunk on the right of the coproduct, so their formulas have the two tensor factors exchanged.

\begin{thm}[{Connes and Kreimer~\cite[Theorem~2]{CK98}}]
\label{thm:Connes_Kreimer}
	 For every commutative
	Hopf algebra $H$ with a $1$-cocycle $C$, there is a unique Hopf algebra morphism
	$f\colon\Hck\to H$ such that $f\circ\Bp=C\circ f$. 
\end{thm}


Therefore, the pair $(\Hck,\Bp)$ is the initial object of the category of commutative Hopf algebras with a $1$-cocycle, whose morphisms are the morphisms of Hopf algebras that intertwine the cocycles. We equip $\NCSym^*$ with a $1$-cocycle, the grafting operator $\Nplus$, so that the record map becomes the unique morphism from $(\Hck,\Bp)$ to $(\NCSym^*,\Nplus)$.

\begin{figure}[h!]
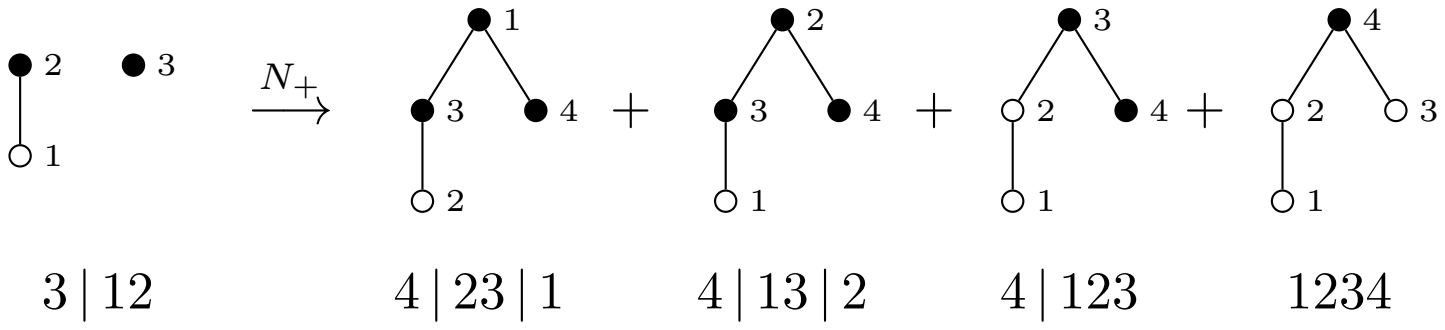

  \centering
  \[
    \begin{array}{
      @{}
      *{2}{c@{\hspace{4mm}}}
      *{6}{c@{\hspace{3mm}}}
      c
      @{}
    }
      \vcenter{\hbox{\PlantingInput}}
      & \stackrel{\Nplus}{\longrightarrow}
      & \vcenter{\hbox{\PlantingAtOne}}
      & +
      & \vcenter{\hbox{\PlantingAtTwo}}
      & +
      & \vcenter{\hbox{\PlantingAtThree}}
      & +
      & \vcenter{\hbox{\PlantingAtFour}}
      \\[8mm]
      3\,|\,12
      & {}
      & 4\,|\,23\,|\,1
      & {}
      & 4\,|\,13\,|\,2
      & {}
      & 4\,|\,123
      & {}
      & 1234
    \end{array}
  \]

  \caption{%
    The grafting operator of $\NCSym^*$. The new root receives the label $a=1,2,3,4$, respectively, and
    the old labels are shifted accordingly.  
  }
  \label{fig:planting}
\end{figure}

 To graft  a labeled forest $(F,L)$ of order $n$ and record partition $\sigma$ onto a new root labeled $a\in[n+1]$, first, relabel $(F,L)$ by the increasing bijection from $[n]$ onto $[n+1]\setminus\{a\}$, which keeps the labels smaller than $a$ and raises the others by one. The new root is a record, and an old record remains a record exactly when its new label exceeds $a$.  Since the root of a bonsai tree carries its largest label, the new record partition, the \dfn{grafted partition $\sigma\langle a\rangle$}, is obtained from $\sigma$, transported to $[n+1]\setminus\{a\}$, by merging $a$ with every block whose maximum is smaller than $a$. For example, if $\sigma = 3|12$, then $\sigma\langle 2\rangle = 4|13|2$ and $\sigma \langle3\rangle = 4|123$. The \dfn{grafting operator} $\Nplus$  of $\NCSym^*$  is defined by
\begin{equation}\label{eq:grafting}
\Nplus(\bp_\sigma^*)=\sum_{a=1}^{n+1}\bp_{\sigma\langle a\rangle}^*.
\end{equation}
Thus, $\Nplus(1)=\bp_1^*$, and  $
	\Nplus(\bp_{3|12}^*)=\bp_{4|23|1}^*+\bp_{4|13|2}^*+\bp_{4|123}^*+\bp_{1234}^*. 
$ Compare with Figure \ref{fig:planting}.

\begin{lem}\label{lem:cocycle}
	The grafting operator $\Nplus$ is a $1$-cocycle of $\NCSym^*$: $\Delta\circ\Nplus=(\Nplus\otimes\mathrm{id})\circ\Delta+1\otimes\Nplus$.
\end{lem}

\begin{proof}
	Let $\sigma$ be a set partition of $[n]$, and $a\in[n+1]$. Below $a$, the grafted partition $\sigma\langle a\rangle$ breaks only at $0$, since the label $1$ shares its
	block either with $a$ or with a label larger than $a$. From $a$ on, the block of $a$ lies below every cut, so $\sigma\langle a\rangle$ breaks at $k$ exactly when
	$\sigma$ breaks at $k-1$. Its lower piece is then the lower piece of $\sigma$, with $a$ inserted as in $\Nplus$, and its upper piece is that of $\sigma$.

	By definition of the coproduct of $\NCSym^*$, Equation~\eqref{eq:dual-coproduct}, summing over $a$, the breaks at $0$ give $1\otimes\Nplus(\bp^*_\sigma)$. Each break of $\sigma$ gives the lower piece with $a$ inserted at every
	possible position, tensored with the upper piece, that is, $\Nplus$ of the lower piece tensored with the upper piece. These terms add up
	to $(\Nplus\otimes\mathrm{id})(\Delta\bp^*_\sigma)$.
\end{proof}


 The \dfn{record map} is the linear map $\cR^*\colon\Hck\to\NCSym^*$ that sends an unlabeled forest $\overline F$ to its dual record symmetric function $\cR^*_{\overline F}$. By Proposition~\ref{prop:mult} and Theorem~\ref{thm:hopf}, it is a morphism of graded Hopf algebras.

\Needspace{10\baselineskip}
\begin{thm}
\label{thm:NCSYMD_universal}
	The grafting operator $\Nplus$ on $\NCSym^*$ has the following properties.
	\begin{enumerate}[label=(\alph*)]
		\item (Grafting rule)  
        $
        \Nplus(\cR_G^*)=\cR_{\Bp(G)}^*$, for every forest $G$. 
        That is, $ \cR^* $ intertwines the grafting operators. Thus, $\Nplus$ lifts $B_+$ to $\NCSym^*.$ 
		
		\item The record map $\cR^* : \Hck\to\NCSym^*$ is the unique Hopf algebra morphism that intertwines  the  grafting operators:
        \[
        \cR^*\circ\Bp=\Nplus\circ\cR^*
        \]
	\item The ungrafting derivation $D$ is a left inverse of $\Nplus$, that is, $D\circ\Nplus=\mathrm{id}$.
    \end{enumerate}
\end{thm}

\begin{proof}
	(a) Give the new root label $a$, and transport a labeling of $G$ to the other labels. A record of $G$ with label greater than $a$ remains a record. A record with label less than $a$ loses to the new root, as does every record above it, because record labels increase along a path. Its entire bonsai tree therefore joins the new root's bonsai tree. Thus, partition $\sigma$ is sent to the grafted partition $\sigma\langle a\rangle$, and every labeling of $\Bp(G)$ arises once.

	(b) Apply the universal property with $H=\NCSym^*$ and $C=\Nplus$. The map $\cR^*$ is already a Hopf morphism, and part~(a) gives the required intertwining, so it is the unique one.

	(c) Finally, in~\eqref{eq:grafting} the label $1$ is a singleton only when $a=1$. If $a>1$, its block either retains a larger maximum or is absorbed into the block of $a$. Applying $D$ therefore keeps just the $a=1$ term and returns $\bp_\sigma^*$.
\end{proof}

 \begin{cor}\label{cor:kernel}
	A linear combination of unlabeled forests $\sum_Fa_F\,F$ lies in the kernel of the record map if and only if $\sum_Fa_F\,\peel_c(F)=0$ for every
	composition $c$.  
\end{cor} 

\begin{proof}
	The record map preserves degrees, and $\peel_c(F)=0$ unless $c$ is a composition of the order of $F$, so both conditions can be checked degree by degree. We may therefore assume that every forest in the combination has order $n$. By linearity and Corollary~\ref{cor:expansion}, the image of the combination is
	\[
		\cR^*\Big(\sum_Fa_F\,F\Big)=\sum_c(c_1-1)!\cdots(c_k-1)!\,\Big(\sum_Fa_F\,\peel_{(c_k,\dots,c_1)}(F)\Big)\,\mathbf P_c^*,
	\]
	the outer sum over the compositions $c=(c_1,\dots,c_k)$ of $n$. The dual record power sums are linearly independent, as noted after Definition~\ref{def:record_power_sum}. Hence the image is zero exactly when each coefficient $(c_1-1)!\cdots(c_k-1)!\sum_Fa_F\,\peel_{(c_k,\dots,c_1)}(F)$ vanishes. The factorials are nonzero, and reversing compositions is a bijection of the compositions of $n$, so this happens exactly when $\sum_Fa_F\,\peel_c(F)=0$ for every composition $c$.
\end{proof}

\begin{rem}[The kernel of the record map]\label{rem:kernel}
Although $\cR^*$ separates unlabeled forests, it is not injective as a linear map. In degrees $1$ to $8$, the kernel has dimensions  $0$, $0$, $0$, $1$, $4$, $16$, $51$, $158$. The degree four linear relation  is: %
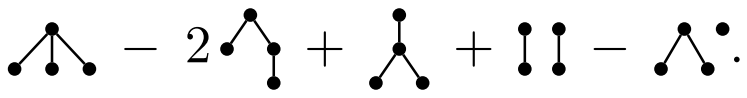
\[
	\medmuskip=8mu plus 2mu minus 4mu
	\inlineTree{\inlineThreeLeafStar}
	- 2\,\inlineTree{\inlineLeafAndPathTree}
	+ \inlineTree{\inlinePlantedYtree}
	+ \inlineTree{\inlinePtwoPtwoforest}
	- \inlineTree{\inlineYtreePoneforest}.
\]

\end{rem}


\subsection{The antipode}
\label{sse:antipode}
We compute the effect of the antipode on the dual record symmetric function.

Let $\overline{F}$ be an unlabeled forest with $k$ component trees, and let $F$ be a forest representing its isomorphism class.
The antipode of $\Hck$ is
\begin{equation}\label{eq:SCK}
	S_{CK}(\overline{F})=\sum_{C\subseteq E(F)}(-1)^{|C|+k}\, \overline{F\setminus C},
\end{equation}
where $F\setminus C$ is the forest obtained by deleting the edges in $C$. For a tree, this is the non-recursive formula of Connes and Kreimer, as a sum over
full cuts~\cite[Section~2]{CK98}, and it extends to forests by multiplicativity. Since deleting $|C|$ edges leaves $k+|C|$ components, it has no cancellations.

Let $S$ denote the antipode of the Hopf algebra $\NCSym^*$. By Theorem~\ref{thm:hopf}, the record map is a morphism of
Hopf algebras $\cR^* : \mathcal H_{CK} \to \NCSym^*$. Thus, it intertwines the antipode $S_{CK}$ of $\mathcal H_{CK}$ with $S$, and Equation~\eqref{eq:SCK} implies that
\begin{equation}\label{eq:SR}
	S\big(\cR^*_F\big)=\sum_{C\subseteq E(F)}(-1)^{|C|+k}\,\cR^*_{F\setminus C},
\end{equation}
where $k$ is the number of component trees of $F$. In the following proposition, we use a sign-reversing involution to simplify this expression.

A vertex $v$ of a labeled forest $(F,L)$ is a \dfn{co-record} if its label is larger than those of all its descendants, that is, if it carries the largest label of $\sub(v)$. A record carries the largest label of the path from it to its root, its principal lower set, and a co-record the largest label of its principal upper set. Co-records are the proper vertices of Gessel and Seo~\cite{GS06}, for the reversed order of the labels. On a path rooted at an endpoint, read from the root, the records are the left-to-right maxima, and the co-records the right-to-left maxima.

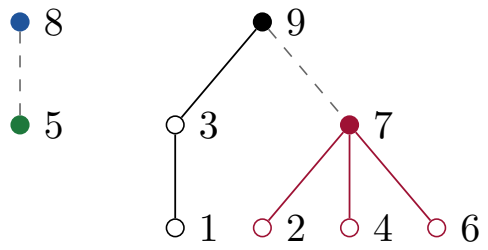
\begin{figure}[h!]
\centering
\forestset{
  pc/.style={draw=#1,edge={#1,line width=0.45pt}},
  pr/.style={draw=#1,fill=#1},
  cutedge/.style={edge={dashed,black!60}},
}
\scalebox{0.75}{\begin{forest}lr,for tree={s sep=6mm}
[,phantom,s sep=12mm
  [,l=8,pr=pblue,baseline [,l=5,pr=pgreen,cutedge]]
  [,l=9,pr=black
    [,l=3,pc=black [,l=1,pc=black]]
    [,l=7,pr=lrred,cutedge [,l=2,pc=lrred] [,l=4,pc=lrred] [,l=6,pc=lrred]]]
]\end{forest}}
\caption{A surviving term of the antipode, $\bp^*_{139|8|2467|5}$. The dashed edges form $C$, each joining a co-record to its parent, and the components of $F\setminus C$ are its bonsai trees.}
\label{fig:antipode}
\end{figure}

\begin{prop}\label{prop:antipode}
	For every forest $F$ with $k$ component trees,
	\[
		S\big(\cR^*_F\big)=\sum_{L}\ \sum_{C}(-1)^{k+|C|}\,\bp^*_{\pi_{F\setminus C}(L)},
	\]
	where $L$ runs over the labelings of $F$ in which every root is a co-record, and $C$ over the sets of edges of $F$ that join a co-record of $(F,L)$ to its parent (Figure~\ref{fig:antipode}). For these pairs, the bonsai trees of $(F\setminus C,L)$ are the components of $F\setminus C$, so $\pi_{F\setminus C}(L)$ has $k+|C|$ blocks, and no two terms cancel.
\end{prop}

\begin{proof}
	By~\eqref{eq:SR}, $S(\cR^*_F)$ is the sum of $(-1)^{k+|C|}\,\bp^*_{\pi_{F\setminus C}(L)}$ over the pairs $(C,L)$ formed by a set $C$ of edges of $F$ and a labeling $L$ of $F$. We pair off most of these terms with opposite signs.

	For a vertex $v$ that is not a root of $F$, let $e_v$ be the edge joining $v$ to its parent. Call $v$ \emph{active} if it is a record of $F\setminus(C\setminus\{e_v\})$, the forest in which $e_v$ is present. Given a pair with an active vertex, let $v$ be the active vertex with the smallest label, and replace $C$ by $C\triangle\{e_v\}$. This does not change which vertices are active. Indeed, a vertex outside $\sub(v)$ keeps the same ancestors, and a vertex of $\sub(v)$ only gains or loses ancestors of $v$, whose labels are smaller than that of $v$, itself one of its ancestors. So the same $v$ is chosen again, and this replacement is an involution. It reverses the sign, since it changes $|C|$ by one, and it preserves the record partition. Indeed, $v$ is a record in both forests, as a root of $F\setminus C$ when $e_v\in C$ and as an active vertex otherwise, so it heads the same bonsai tree, and the other records are unchanged. So the terms of the pairs with an active vertex cancel.

	It remains to show that no vertex is active exactly when the roots of the components of $F\setminus C$ are co-records. For a vertex $w$ that is not a root of $F$, let $\rho(w)$ be the root of its parent's component in $F\setminus C$. If these roots are co-records, then $L(w)<L(\rho(w))$, and $\rho(w)$ is an ancestor of $w$ in $F\setminus(C\setminus\{e_w\})$, so $w$ is not active. Conversely, suppose that no vertex is active. We show that $L(w)<L(\rho(w))$ by induction on the depth of $w$. Since $w$ is not active, some ancestor $x$ of $w$ in $F\setminus(C\setminus\{e_w\})$ carries a larger label. Either $x=\rho(w)$, or $x$ lies in the component of $\rho(w)$ and is not its root, so that $\rho(x)=\rho(w)$ and $L(w)<L(x)<L(\rho(w))$ by induction. Following $\rho$ upwards, every vertex carries a smaller label than each of its proper ancestors that is the root of a component, so these roots are co-records. Then each component of $F\setminus C$ carries its largest label at its root, so its bonsai trees are its components, and $\pi_{F\setminus C}(L)$ has $k+|C|$ blocks. The sign $(-1)^{k+|C|}$ depends only on this partition, so no two remaining terms cancel.
\end{proof}
 
The antipode exchanges lower and upper sets of $F$, viewed as a poset ordered by ancestry.  



\section{The Hopf algebra of record quasisymmetric functions}\label{sec:image}
The image $\cR^*(\Hck)$ of the Connes--Kreimer algebra under the record map is a Hopf subalgebra of $\NCSym^*$, and we show that, in its basis of dual record power sums $\mathbf P^*_c$, it is precisely the shuffle Hopf algebra on the positive integers.  
We call $\cR^*(\Hck)$  the Hopf algebra of \dfn{record quasisymmetric functions}, and denote it by $\RQSym$.

    \begin{prop}
    \label{prop:shuffle}
	The shuffle product of dual record power sums is described by
	$
		\mathbf P^*_c\shuffle\mathbf P^*_d=\sum_e\mathbf P^*_e,
	$
	the sum over the shuffles $e$ of the sequences $c$ and $d$, counted with multiplicity.
    \end{prop}
    \begin{proof}
    The shuffle of $\bp^*_\sigma$ and $\bp^*_\tau$
	transports $\sigma$ and $\tau$ to complementary sets of labels, and transport preserves the order of the maxima of the blocks.
	Thus, the coefficient of $\bp^*_\pi$ in $\mathbf P_c^*\shuffle\mathbf P_d^*$ is the number of ways to choose blocks of $\pi$ whose sizes, in decreasing order of
	their maxima, form $c$, while the others form $d$.  
\end{proof}
    
\begin{prop}
\label{prop:Ushuffle}
	For every composition $c$,
	$
		\Delta\mathbf P^*_c=\sum_{c=de}\mathbf P^*_e\otimes\mathbf P^*_d,
	$
	the sum over the ways of writing $c$ as a concatenation $de$. Consequently, the primitive elements of degree $n$ in the span of the dual record power sums are the multiples of $\mathbf P^*_{(n)}$. 
    
    Moreover, the graded dual of this span is the quotient of $\NCSym$ by the span of the differences $\bp_\pi-\bp_\sigma$ with $\Foata(\pi)=\Foata(\sigma)$. In it, the classes $g_n$ of the power sums $\bp_{[n]}$ freely generate an associative algebra, and the products $g_{c_k}\cdots g_{c_1}$, the classes of the power sums of the interval partitions with blocks of sizes $c_k,\dots,c_1$ from left to right, form the basis dual to the $\mathbf P^*_c$.
\end{prop}

\begin{proof}
	If $\pi\in\Pi_n$ breaks at $k$, every block contained in $[n]\setminus[k]$ has a larger maximum than every block contained in $[k]$, so $\Foata(\pi)$ is the concatenation of $\Foata\big(\std(\pi|_{[n]\setminus[k]})\big)$ and $\Foata(\pi|_{[k]})$. Conversely, set partitions $\sigma$ of $[k]$ and $\tau$ of $[n-k]$ determine a unique $\pi$ that breaks at $k$, with $\pi|_{[k]}=\sigma$ and $\std(\pi|_{[n]\setminus[k]})=\tau$, formed by the blocks of $\sigma$ and those of $\tau$ raised by $k$. So~\eqref{eq:dual-coproduct}, summed over the $\pi$ with $\Foata(\pi)=c$, gives the formula for $\Delta\mathbf P^*_c$.	Let $x=\sum_ca_c\mathbf P^*_c$ be primitive, and let $c=(c_1,\dots,c_k)$ have $k\ge2$ parts. In $\Delta x$, the term $\mathbf P^*_{(c_2,\dots,c_k)}\otimes\mathbf P^*_{(c_1)}$ comes only from $\mathbf P^*_c$, so $a_c=0$. Conversely, $\mathbf P^*_{(n)}$ is primitive, since $(n)$ is not a concatenation of two nonempty compositions.

	Since the homogeneous components of $\NCSym$ are finite dimensional, the graded dual of $\NCSym^*$ is $\NCSym$, through the pairing $\langle\bp_\sigma,\bp^*_\pi\rangle=\delta_{\sigma\pi}$, and the graded dual of the span $W$ of the dual record power sums is the quotient $\NCSym/W^\perp$. Since $\langle\bp_\pi,\mathbf P^*_c\rangle$ is $1$ if $\Foata(\pi)=c$ and $0$ otherwise, $W^\perp$ is spanned by the differences $\bp_\pi-\bp_\sigma$ with $\Foata(\pi)=\Foata(\sigma)$, and the class of $\bp_\pi$ depends only on $\Foata(\pi)$. Since $W$ is a subcoalgebra, by the first part, $W^\perp$ is an ideal, and the product of the quotient is induced by that of $\NCSym$. By duality with~\eqref{eq:dual-coproduct}, $\bp_\sigma\bp_\tau=\bp_{\sigma|\tau}$, where $\sigma|\tau$ is formed by the blocks of $\sigma$ and those of $\tau$ raised by the order of $\sigma$. So $g_{c_k}\cdots g_{c_1}$ is the class of $\bp_\iota$, where $\iota$ is the interval partition whose blocks, from left to right, have sizes $c_k,\dots,c_1$. Listing these blocks in decreasing order of their maxima reads them from right to left, so $\Foata(\iota)=c$, and $\iota$ is the only interval partition with this Foata composition. Hence $g_{c_k}\cdots g_{c_1}$ takes the value $1$ on $\mathbf P^*_c$ and $0$ on the other dual record power sums, and these products form the basis dual to the $\mathbf P^*_c$. In particular, the words in $g_1,g_2,\dots$ are linearly independent, so these elements freely generate an associative algebra.
\end{proof}
 
The \dfn{shuffle Hopf algebra} on the positive integers has a basis indexed by the words with letters in $\mathbb Z_{>0}$, graded by their sum, so that a basis of its component of degree $n$ is given by the compositions of $n$. The product of two words is the sum of their shuffles, counted with multiplicity, its coproduct deconcatenates words, and the empty word is the unit. It is commutative but not cocommutative~\cite[Chapter~1]{Reu93}. 

Our aim is to show that $\RQSym$ is the span of the dual record power sums. By~\eqref{eq:dual-expansion}, every dual record symmetric function is a linear combination of dual record power sums, so $\RQSym$ is contained in their span. By Propositions~\ref{prop:shuffle} and~\ref{prop:Ushuffle}, this span is a Hopf subalgebra of $\NCSym^*$, isomorphic to the shuffle Hopf algebra through $\mathbf P^*_c\mapsto(c_k,\dots,c_1)$, and over $\Q$, the shuffle Hopf algebra is isomorphic to $\QSym$~\cite[Theorem~3.3]{Hof00}. It still remains to be shown that, conversely, every dual record power sum is a linear combination of dual record symmetric functions. 

Since the record map is not injective (Remark~\ref{rem:kernel}), counting forests is not enough. Instead, we need $2^{n-1}$ forests of order $n$ whose dual record symmetric functions are linearly independent. To find them, we use two further tools, the weak order quasisymmetric function and the noncommutative symmetric functions, which we introduce in the next two subsections.  Lemma~\ref{lem:depth} shows that the forests with prescribed numbers of vertices at each depth satisfy our requirement, and Theorem~\ref{thm:rqsym} concludes that $\RQSym$ is the span of the dual record power sums.


\subsection{The weak order quasisymmetric function}\label{sec:ppart}

We show that the universal morphism $\mathcal U$ of Aguiar, Bergeron and Sottile (with respect to the character $\zeta$ that sends each $\bp_\sigma^*$ to $1/n!$ for $\sigma\in\Pi_n$) sends the dual record symmetric function of each forest to its weak order quasisymmetric function, the generating function of its weak $P$-partitions introduced by Hasebe and Tsujie~\cite{HT17} (Theorem~\ref{thm:theta}).  

The \dfn{monomial quasisymmetric function}  $M_\alpha$ is defined as $M_\alpha=\sum_{i_1<\dots<i_k}x_{i_1}^{\alpha_1}\cdots x_{i_k}^{\alpha_k}$, where $\alpha=(\alpha_1,\dots,\alpha_k)$ is a composition of $n$. Since a composition of $n$ is determined by its set $S\subseteq[n-1]$ of partial sums $\alpha_1,\alpha_1+\alpha_2,\dots,\alpha_1+\dots+\alpha_{k-1}$, we also write $M_S=M_\alpha$. Then, $M_S$ is the sum of the monomials $x_{i_1}\cdots x_{i_n}$ with $i_1\le\dots\le i_n$ and $i_j<i_{j+1}$ exactly when $j\in S$. The \dfn{fundamental quasisymmetric functions} of Gessel~\cite{Ges84} are $L_S=\sum_{T\supseteq S}M_T$, the sums of the same monomials with $i_j<i_{j+1}$ whenever $j\in S$, and we also write $L_\alpha=L_S$. Both families are bases of $\QSym$, a graded connected Hopf algebra with the ordinary product and the coproduct $\Delta M_\alpha=\sum_{\alpha=\beta\gamma}M_\beta\otimes M_\gamma$.
 
A \dfn{weak $P$-partition} of a forest $F$ is a map $f$ from its vertices to the positive integers such that $f(u)\le f(v)$ whenever $u$ is an ancestor of $v$, that is, an order-preserving map in the sense of Gessel's theory of $P$-partitions~\cite{Ges84}. Their generating function is the \dfn{weak order quasisymmetric function} of Hasebe and Tsujie~\cite{HT17},
\[
	\Gamma(F)=\sum_f\prod_{v\in V(F)}x_{f(v)},
\]
the sum over the weak $P$-partitions $f$ of $F$. A weak $P$-partition with values exactly $1,\dots,k$ amounts to the chain of trunks $\emptyset=A_0\subsetneq A_1\subsetneq\dots\subsetneq A_k=V(F)$, with $A_j=f^{-1}([j])$, so
$
	\Gamma(F)=\sum M_{\{|A_1|,\dots,|A_{k-1}|\}},
$
the sum over the chains of trunks of $F$. In particular, $\Gamma(F)$ depends only on the unlabeled forest, and it is multiplicative over disjoint unions.

\begin{ex}\label{ex:chains}
Let $T$ be the tree with a root $r$ and two children $a$ and $b$. The weak $P$-partition $f(r)=f(a)=1$, $f(b)=2$ gives $A_1=f^{-1}(\{1\})=\{r,a\}$ and $A_2=V(T)$, that is, the chain
	$\emptyset\subsetneq\{r,a\}\subsetneq\{r,a,b\},
	$
with fibers of sizes $2$ and $1$. It contributes to the coefficient of $M_{(2,1)}$. The trunks of $T$ are $\emptyset$, $\{r\}$, $\{r,a\}$, $\{r,b\}$ and $\{r,a,b\}$, and the chains between $\emptyset$ and $\{r,a,b\}$ give
	$
		\Gamma(T)=M_{(3)}+M_{(1,2)}+2M_{(2,1)}+2M_{(1,1,1)}.
	$
    Compare with Example~\ref{ex:four}.
\end{ex}
\begin{figure}[h]
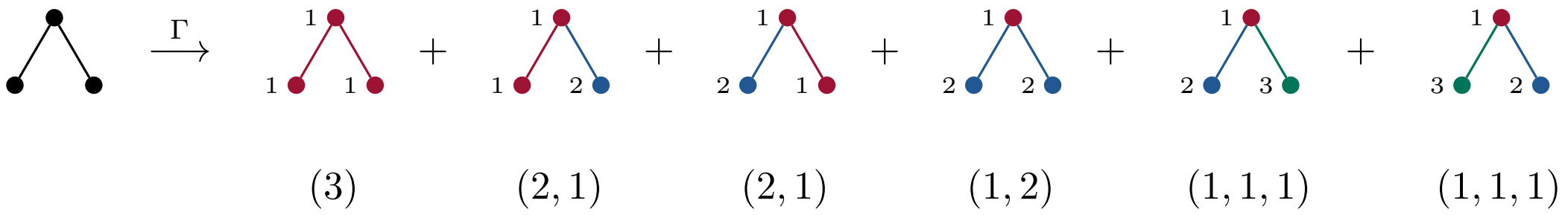

  \[
    \begin{array}{
      @{}
      *{2}{c@{\hspace{4mm}}}
      *{10}{c@{\hspace{3mm}}}
      c
      @{}
    }
      \centering
      \vcenter{\hbox{\YtreeDeltaInput}}
      & \stackrel{\Gamma}{\longrightarrow}
      & \vcenter{\hbox{\YtreeDeltaI}}
      & +
      & \vcenter{\hbox{\YtreeDeltaII}}
      & +
      & \vcenter{\hbox{\YtreeDeltaIII}}
      & +
      & \vcenter{\hbox{\YtreeDeltaIV}}
      & +
      & \vcenter{\hbox{\YtreeDeltaV}}
      & +
      & \vcenter{\hbox{\YtreeDeltaVI}}
           \\[8mm]
      & {}
      & \ \ (3)
      & {}
      & \ \ (2,1)
      & {}
      & \ \ (2, 1)
      & {}
      & \ \ (1, 2)
      & {}
      & \ \ (1, 1, 1)
      & {}
      & \ \ (1, 1, 1)
    \end{array}
  \]
 \caption{The weak order quasisymmetric function of the tree $T$ of Example~\ref{ex:chains}. }
\end{figure}

The \dfn{grafting operator} $\Qplus$ of $\QSym$ is the linear map with $\Qplus(1)=M_{(1)}$ and
$
	\Qplus(M_\alpha)=M_{(1,\alpha_1,\dots,\alpha_k)}+M_{(\alpha_1+1,\alpha_2,\dots,\alpha_k)}.$  The grafting operator $\Qplus$ records where the new root goes: it takes the smallest value of a weak $P$-partition, either alone, which prepends a part $1$, or together with the smallest existing values, which adds $1$ to the first part. Equivalently, 
    $\Qplus(M_S)=M_{\{1\}\cup(S+1)}+M_{S+1},
$
where $S+1=\{s+1:s\in S\}$.

In the fundamental basis, $\Qplus$ is simply a shift: $\Qplus(L_S)=L_{S+1}$, where $L_S$ has degree $n$ and $L_{S+1}$ degree $n+1$. Indeed, as $T$ runs over the sets with $S\subseteq T\subseteq[n-1]$, the sets $T+1$ and $\{1\}\cup(T+1)$ run exactly once over the sets $U$ with $S+1\subseteq U\subseteq[n]$.

\begin{lem}\label{lem:Gammagraft}\label{lem:Qplus}
	The grafting operator $\Qplus$ is a $1$-cocycle of $\QSym$, and $\Gamma$ intertwines the grafting operators $\Bp$ of $\Hck$ and $\Qplus$ of $\QSym$, that is, $\Gamma(\Bp(G))=\Qplus(\Gamma(G))$ for every forest $G$. Therefore, $\Gamma$ is a morphism of algebras with $1$-cocycles, from $(\Hck,\Bp)$ to $(\QSym,\Qplus)$.
\end{lem}

\begin{proof}
	Deconcatenating $M_{(1,\alpha)}$ or $M_{(\alpha_1+1,\alpha_2,\dots)}$ either cuts before the first part, which gives $1\otimes\Qplus(M_\alpha)$, or keeps the first part in the left factor, which gives $\Qplus$ applied to the left factor of a deconcatenation of $M_\alpha$. So $\Qplus$ is a $1$-cocycle.
	For the intertwining, the root $r$ of $\Bp(G)$ lies in every nonempty trunk, so every chain of trunks $\emptyset=A_0\subsetneq A_1\subsetneq\dots\subsetneq A_k=V(G)$ of $G$, with set of sizes $S$, gives exactly two chains of trunks of $\Bp(G)$, namely
	$\emptyset\subsetneq\{r\}\subsetneq\{r\}\cup A_1\subsetneq\dots\subsetneq\{r\}\cup A_k$
		 and $
		\emptyset\subsetneq\{r\}\cup A_1\subsetneq\dots\subsetneq\{r\}\cup A_k,
	$
	with sets of sizes $\{1\}\cup(S+1)$ and $S+1$, and every chain of trunks of $\Bp(G)$ arises once.
\end{proof}

A \dfn{character} of a graded connected Hopf algebra $H$ is a multiplicative linear map $\zeta\colon H\to\Q$. By~\cite[Theorem~4.1]{ABS06}, each character determines a unique morphism of graded Hopf algebras $\mathcal U_\zeta\colon H\to\QSym$ such that, for each $h$ homogeneous of degree $n$, the coefficient of $M_{(n)}$ in $\mathcal U_\zeta(h)$ is $\zeta(h)$. Explicitly, the coefficient of $M_\beta$, for $\beta=(\beta_1,\dots,\beta_k)$, is $\zeta^{\otimes k}$ applied to the component of $\Delta^{(k-1)}(h)$ of multidegree $\beta$. 
We use as character of $\NCSym^*$ the linear map $\zeta(\bp_\sigma^*)=1/n!$ for $\sigma\in\Pi_n$. It is multiplicative, since $\bp^*_\sigma\shuffle\bp^*_\tau$ has $\binom{n+m}{n}$ terms, for $\sigma\in\Pi_n$ and $\tau\in\Pi_m$, and 
$\zeta(\cR^*_F)=1,$
 for every forest $F$.  We write $\mathcal U$ for $\mathcal U_\zeta$, and show that $\mathcal U(\cR^*_F)=\Gamma(F)$ for every forest $F$. 

\begin{thm}[The universal image of a record function]
\label{thm:theta}
	Let $\mathcal U\colon\NCSym^*\to\QSym$ be the universal morphism of Aguiar, Bergeron and Sottile~\cite{ABS06} associated with the character $\zeta$ of $\NCSym^*$ given by $\zeta(\bp^*_\sigma)=1/n!$ for $\sigma\in\Pi_n$. Then
	\begin{enumerate}[label=(\alph*)]
		\item $\mathcal U$ intertwines the grafting operators $\Nplus$ and $\Qplus$, that is, $\mathcal U\circ\Nplus=\Qplus\circ\mathcal U$, and
		\item $\mathcal U(\cR^*_F)=\Gamma(F)$ for every forest $F$, that is, $\Gamma=\mathcal U\circ\cR^*$.
	\end{enumerate}
\end{thm}

\begin{proof}
	(a) Call a composition $\beta$ of $n$ \emph{compatible} with $\tau\in\Pi_n$ if $\tau$ breaks at each partial sum of $\beta$. By the explicit form of $\mathcal U$, $\mathcal U(\bp^*_\tau)=\sum_\beta M_\beta/\beta!$, over the compositions compatible with $\tau$, where $\beta!=\beta_1!\,\beta_2!\cdots$. Let $\sigma\in\Pi_n$. By the proof of Lemma~\ref{lem:cocycle}, a composition $\beta$ of $n+1$ is compatible with $\sigma\langle a\rangle$ exactly when $\beta_1\ge a$ and $\sigma$ breaks at every partial sum of $\beta$ minus one. Such a $\beta$ arises for exactly $\beta_1$ values of $a$, so $\mathcal U(\Nplus(\bp^*_\sigma))=\sum_\beta\beta_1\,M_\beta/\beta!$ over these compositions. If $\beta_1=1$, then $\beta=(1,\alpha)$ with $\alpha$ compatible with $\sigma$, and if $\beta_1\ge2$, then $\beta=(\alpha_1+1,\alpha_2,\dots)$ with $\alpha$ compatible with $\sigma$. In both cases $\beta_1/\beta!=1/\alpha!$, so the sum is $\Qplus(\mathcal U(\bp^*_\sigma))$.

	(b) The map $\Gamma$ is a morphism of graded Hopf algebras $\Hck\to\QSym$. It is multiplicative, and cutting a chain of trunks of $F$ at one of its trunks $A$ gives a chain of trunks of $A$ and one of $F\setminus A$, which shows that $\Delta\Gamma(F)=\sum_A\Gamma(A)\otimes\Gamma(F\setminus A)$, the sum over the trunks $A$ of $F$. So $\Gamma$ and $\mathcal U\circ\cR^*$ are both morphisms of graded Hopf algebras from $\Hck$ to $\QSym$, the second by Theorem~\ref{thm:NCSYMD_universal}. For a forest $F$ of order $n$, the coefficient of $M_{(n)}$ in $\Gamma(F)$ is $1$, given by the constant weak $P$-partition, and the coefficient of $M_{(n)}$ in $\mathcal U(\cR^*_F)$ is $\zeta(\cR^*_F)=1$. So both morphisms correspond to the character of $\Hck$ that takes the value $1$ on every forest, and they agree by the uniqueness in~\cite[Theorem~4.1]{ABS06}.
\end{proof}

  \begin{rem}\label{rem:records-P-partitions}
	The identity $\mathcal U(\cR^*_F)=\Gamma(F)$ of Theorem~\ref{thm:theta} also has a bijective proof, which explains how records relate to weak $P$-partitions. The record partition of a labeling $L$ of $F$ breaks at $k$ exactly when the vertices with the $k$ smallest labels form a trunk. Indeed, if they form a trunk $A$, a vertex outside $A$ lies in the bonsai tree of its nearest record among itself and its ancestors, which carries a larger label and is therefore outside $A$. Conversely, if the record partition breaks at $k$, the parent of a vertex with label at most $k$ either lies in the same bonsai tree or has a smaller label than this vertex, which is then a record. So, for a composition $\beta$ with partial sums $s_1<\dots<s_{k-1}$, the labelings whose record partitions break at every $s_j$ correspond to the chains of trunks $A_1\subsetneq\dots\subsetneq A_k$ with differences of sizes $\beta$, that is, to the weak $P$-partitions with fibers of sizes $\beta$, together with one of the $\beta!$ ways of labeling the vertices of each difference $A_j\setminus A_{j-1}$ with the labels between $s_{j-1}+1$ and $s_j$. Since $\mathcal U(\bp^*_\tau)=\sum_\beta M_\beta/\beta!$, the sum over the compositions $\beta$ at whose partial sums $\tau$ breaks, comparing the coefficients of $M_\beta$ gives $\mathcal U(\cR^*_F)=\Gamma(F)$.
\end{rem}

\subsection{The Hopf algebra of noncommutative symmetric functions}

Another important noncommutative analogue of $\Sym$ is the Hopf algebra $\NSym$ of \dfn{noncommutative symmetric functions} of Gelfand, Krob, Lascoux, Leclerc, Retakh and Thibon~\cite{GKLLRT95}. Defined as the free associative algebra on noncommuting \dfn{elementary functions} $\Lambda_1,\Lambda_2,\dots$, it is  also freely generated by other families: the \dfn{complete functions} $S_1,S_2,\dots$, the \dfn{power sums of the first kind} $\Psi_1,\Psi_2,\dots$, and the \dfn{power sums of the second kind} $\Phi_1,\Phi_2,\dots$. The passage from one family to another is encoded in their generating series. Writing $\sigma(t)=\sum_kS_kt^k$, $\lambda(t)=\sum_k\Lambda_kt^k$ and $\psi(t)=\sum_{k\ge1}\Psi_kt^{k-1}$, with $S_0=\Lambda_0=1$, they are related by equations~\cite[Definition~3.1]{GKLLRT95}
$
	\sigma(t)\lambda(-t)=1,$
    $\sigma'(t)=\sigma(t)\,\psi(t),$ and
$\sigma(t)=\exp\Big(\sum_{k\ge1}\Phi_k\frac{t^k}k\Big).
$
In terms of coefficients, the second relation is Newton's identity $nS_n=\sum_{k=0}^{n-1}S_k\Psi_{n-k}$~\cite[Proposition~3.3]{GKLLRT95}. For a composition $c=(c_1,\dots,c_k)$, the products $S^c=S_{c_1}\cdots S_{c_k}$ form a basis of $\NSym$, and so do the products $\Lambda^c$, $\Psi^c$ and $\Phi^c$, defined in the same way~\cite[Note~3.5]{GKLLRT95}. The pairing $\langle S^d,M_c\rangle=\delta_{cd}$ identifies $\NSym$ with the graded dual of $\QSym$, and the product of $\NSym$ is dual to the coproduct of $\QSym$, that is, $\langle PQ,f\rangle=\langle P\otimes Q,\Delta f\rangle$. Under this pairing, the ribbon Schur functions form the basis dual to the fundamental quasisymmetric functions~\cite[Theorem~6.1]{GKLLRT95}. 

First, we show that the pairing with $\Gamma(F)$ gives a small dictionary between bases of $\NSym$ and forests. The complete function $S_n$ detects all forests of order $n$, the elementary function $\Lambda_n$ detects forests without edges, the power sum $\Psi_n$ detects trees, the power sum $\Phi_n$ detects trees with a rational weight to be described shortly, and the ribbon Schur functions count linear extensions by descents.

For a forest $G$, its \dfn{order polynomial} $\Omega_G(m)$, introduced by Stanley~\cite{Sta72}, is the number of weak $P$-partitions of $G$ with values in $[m]$. For a polynomial $f(m)$, we write $[m^1]\,f(m)$ for the coefficient of $m$ in $f(m)$. For instance, a path with $k$ vertices has $\Omega_G(m)=\binom{m+k-1}k$, so $[m^1]\,\Omega_G(m)=1/k$.

\begin{thm}\label{thm:peeling}
	Let $F$ be a forest and $c=(c_1,\dots,c_k)$ a composition. The pairing with $\Gamma(F)$ counts the chains of trunks $\emptyset=A_0\subsetneq A_1\subsetneq\dots\subsetneq A_k=V(F)$ with $|A_i\setminus A_{i-1}|=c_i$ for every $i$, as follows:
	\begin{enumerate}[label=(\alph*),leftmargin=2.5em]
		\item $\langle S^c,\Gamma(F)\rangle$ is the number of all such chains;
		\item $\langle\Lambda^c,\Gamma(F)\rangle$ is the number of those whose differences are antichains;
		\item $\langle\Psi^c,\Gamma(F)\rangle=\peel_c(F)$ is the number of those whose differences are trees;
		\item $\langle\Phi^c,\Gamma(F)\rangle$ is the sum, over those whose differences are trees $T_1,\dots,T_k$, of the weights $\prod_ic_i\,[m^1]\,\Omega_{T_i}(m)$.
	\end{enumerate}
\end{thm}

\begin{proof}
	By the definition of the pairing, $\langle S^c,\Gamma(F)\rangle$ is the coefficient of $M_c$ in $\Gamma(F)$, which is the number of chains of trunks whose differences have sizes $c_1,\dots,c_k$. This proves~(a).

	The other parts rest on a description of pairings with products. If $A$ is a trunk of $F$, the trunks of the forest $A$ are the trunks of $F$ contained in $A$, so iterating the coproduct of $\Hck$ cuts $F$ along chains of trunks, $\Delta^{(k-1)}(F)=\sum F_1\otimes\dots\otimes F_k$, the sum over the chains of trunks $\emptyset=A_0\subseteq A_1\subseteq\dots\subseteq A_k=V(F)$, where $F_i$ is the forest formed by $A_i\setminus A_{i-1}$.
    Since $\Gamma=\mathcal U\circ\cR^*$ is a morphism of coalgebras and the product of $\NSym$ is dual to the coproduct of $\QSym$, that is,  $\langle PQ,f\rangle=\langle P\otimes Q,\Delta f\rangle$, it follows that for all $y_1,\dots,y_k$ in $\NSym$,
	\begin{equation}\label{eq:pairprod}
		\langle y_1\cdots y_k,\Gamma(F)\rangle=\sum\,\langle y_1,\Gamma(F_1)\rangle\cdots\langle y_k,\Gamma(F_k)\rangle,
	\end{equation}
	with the same sum. When each $y_i$ is homogeneous of degree $c_i$, only the chains with $|F_i|=c_i$ contribute. Note also that, by~(a), $\langle S_m,\Gamma(H)\rangle=1$ for every forest $H$ of order $m$, including the empty forest.

	We claim that for every forest $G$ of order $n$,
	\[
		\langle\Lambda_n,\Gamma(G)\rangle=\begin{cases}1&\text{if $G$ has no edges,}\\0&\text{otherwise,}\end{cases}\qquad
		\langle\Psi_n,\Gamma(G)\rangle=\begin{cases}1&\text{if $G$ is a tree,}\\0&\text{otherwise,}\end{cases}
	\]
	and that $\langle\Phi_n,\Gamma(G)\rangle=n\,[m^1]\,\Omega_G(m)$, which vanishes unless $G$ is a tree. Granting the claim, apply~\eqref{eq:pairprod} with $y_i=\Lambda_{c_i}$: a chain contributes $1$ if each of its differences has no edges, and $0$ otherwise, which proves~(b). Similarly, with $y_i=\Psi_{c_i}$, the chains that contribute are the peelings whose pieces have sizes $c_1,\dots,c_k$, each with weight $1$, which proves~(c). Finally, with $y_i=\Phi_{c_i}$, the same peelings contribute, with weight $\prod_ic_i\,[m^1]\,\Omega_{T_i}(m)$, which proves~(d).	We prove the first two parts of the claim by induction on $n$, pairing the relations between generators with $\Gamma(G)$ and applying~\eqref{eq:pairprod} with two factors. In both cases, the first factor pairs with a trunk $A$ of $G$, with value $1$, and the second with the pruned forest $G\setminus A$, which contains the descendants of each of its vertices.

	For the elementary functions, the coefficient of $t^n$ in $\sigma(t)\lambda(-t)=1$ gives $\sum_j(-1)^jS_{n-j}\Lambda_j=0$, and so
	$
		\sum_A(-1)^{|G\setminus A|}\,\langle\Lambda_{|G\setminus A|},\Gamma(G\setminus A)\rangle=0,
	$
	the sum over all the trunks $A$ of $G$. The empty trunk contributes $(-1)^n\langle\Lambda_n,\Gamma(G)\rangle$, and by induction, every other trunk contributes $(-1)^{|G\setminus A|}$ if its pruned forest has no edges, and $0$ otherwise. A pruned forest has no edges exactly when it consists of leaves, that is, of vertices without children, and conversely every set of leaves is a pruned forest. So, writing $L$ for the set of leaves of $G$,
	$
		(-1)^n\langle\Lambda_n,\Gamma(G)\rangle=-\sum_{U\subseteq L,\ U\ne V(G)}(-1)^{|U|}.
	$
	If $G$ has no edges, then $L=V(G)$, and the right side is $(-1)^n$. Otherwise, $L$ is a nonempty proper subset of $V(G)$, and the right side vanishes.

	For the power sums of the first kind, Newton's identity gives, summing over the trunks $A \neq V(G)$,
	$
		n=\sum_{k=0}^{n-1}\langle S_k\Psi_{n-k},\Gamma(G)\rangle=\sum_A\langle\Psi_{n-|A|},\Gamma(G\setminus A)\rangle
	$.   The empty trunk contributes $\langle\Psi_n,\Gamma(G)\rangle$, and by induction, every other trunk contributes $1$ if its pruned forest is a tree, and $0$ otherwise. A pruned forest that is a tree, with root $v$, is the subtree $\sub(v)$, and conversely the complement of the subtree of any vertex is a trunk. So the trunks whose pruned forest is a tree are the $n$ complements of the subtrees of the vertices of $G$, and the empty trunk is one of them exactly when $G$ is a tree. Hence
	\[
		n=\langle\Psi_n,\Gamma(G)\rangle+\begin{cases}n-1&\text{if $G$ is a tree,}\\n&\text{otherwise.}\end{cases}
	\]

	For the power sums of the second kind, no induction is needed. Taking logarithms, $\sum_k\Phi_kt^k/k=\log\sigma(t)$, so $\Phi_n=n\sum_I(-1)^{\ell(I)-1}S^I/\ell(I)$, the sum over the compositions $I$ of $n$. By~(a), $\langle\Phi_n,\Gamma(G)\rangle=n\sum_\ell(-1)^{\ell-1}c_\ell/\ell$, where $c_\ell$ is the number of chains of trunks of $G$ of length $\ell$ with nonempty differences. On the other hand, a weak $P$-partition with values in $[m]$ amounts to such a chain together with the set of $\ell$ values it uses, so $\Omega_G(m)=\sum_\ell c_\ell\binom m\ell$, and the coefficient of $m$ in $\binom m\ell$ is $(-1)^{\ell-1}/\ell$. Finally, $\Omega$ is multiplicative over disjoint unions, and $\Omega_H(0)=0$ for every nonempty forest $H$, so the order polynomial of a forest with several components has no linear term.
\end{proof}

The \dfn{ribbon Schur functions} $R_c$ are defined by $S^c=\sum_dR_d$, where we sum over the compositions $d$ obtained from $c$ by adding groups of consecutive parts~\cite[(62)]{GKLLRT95}. Their pairings with $\Gamma(F)$ are given by the fundamental theorem of $P$-partitions of Stanley and Gessel, which we restate in the language of $\NSym$.

A \dfn{linear extension} of $F$ is an ordering $w=v_1,\dots,v_n$ of its vertices in which every vertex comes after its ancestors. Equivalently, it is a complete chain of trunks, adding one vertex at a time, or an \dfn{increasing labeling}, in which $v_i$ receives the label $i$. Fix an increasing labeling $\omega$ of $F$. The \dfn{descent set} of a linear extension $w=v_1,\dots,v_n$ is
$
	\mathrm{Des}(w)=\{i\in[n-1]:\ \omega(v_i)>\omega(v_{i+1})\},
$
the set of positions where $w$ and $\omega$ disagree on the order of two consecutive vertices.

\begin{prop}[{\cite{Sta72,Ges84}}]\label{prop:ribbon}
	Let $F$ be a forest of order $n$, and let $c$ be a composition of $n$ whose set of partial sums is $S$. Then $\langle R_c,\Gamma(F)\rangle$ is the number of linear extensions $w$ of $F$ with $\mathrm{Des}(w)=S$.
\end{prop}

\begin{proof}
	Since the ribbon Schur functions are dual to the fundamental quasisymmetric functions,  $\langle R_c,\Gamma(F)\rangle$ is the coefficient of $L_c$ in $\Gamma(F)$. The fundamental theorem of $P$-partitions expands the generating function of the $(F,\omega)$-partitions as $\sum_wL_{\mathrm{Des}(w)}$, the sum over the linear extensions $w$ of $F$. Since $\omega$ is increasing, the $(F,\omega)$-partitions are the maps that weakly increase away from the roots, with no strict inequality required, that is, the weak $P$-partitions of $F$. So $\Gamma(F)=\sum_wL_{\mathrm{Des}(w)}$, and the proposition follows. 
    In particular, this shows that while descent sets depend on the increasing labeling $\omega$ of $F$,  their distribution does not.
\end{proof}

 We now define a family of bases for $\QSym$, its \dfn{forest bases}, each defined as follows.
For each composition $d=(d_1,\dots,d_h)$ of $n$, fix a forest $F_d$ with exactly $d_j$ vertices at depth $j$, for $j=1,\dots,h$. A composition $c$ is \dfn{dominated} by $d$ if $c_1+\dots+c_j\le d_1+\dots+d_j$ for every $j\ge1$, where a partial sum with more terms than parts equals $n$.

\begin{lem}\label{lem:depth}
	Let $d$ be a composition of $n$. Then $\langle\Lambda^d,\Gamma(F_d)\rangle=1$, and $\langle\Lambda^c,\Gamma(F_d)\rangle=0$ for every composition $c$ of $n$ that is not dominated by $d$. Consequently, the functions $\Gamma(F_d)$, for the compositions $d$ of $n$, form a basis of the homogeneous component of degree $n$ of $\QSym$.
\end{lem}

\begin{proof}
	By Theorem~\ref{thm:peeling}(b), $\langle\Lambda^c,\Gamma(F_d)\rangle$ is the number of chains of trunks $\emptyset=A_0\subsetneq A_1\subsetneq\dots\subsetneq A_k=V(F_d)$ whose differences are antichains of sizes $c_1,\dots,c_k$. In such a chain, every vertex of $A_j$ has depth at most $j$. Indeed, a vertex of $A_j\setminus A_{j-1}$ that is not a root has its parent in $A_j$, since $A_j$ is a trunk, but not in the antichain $A_j\setminus A_{j-1}$, so its parent lies in $A_{j-1}$, and by induction has depth at most $j-1$. Hence $|A_j|\le d_1+\dots+d_j$, so $c$ is dominated by $d$. For $c=d$, equality forces $A_j$ to be the set of vertices of depth at most $j$, so there is exactly one such chain. Thus the matrix $\big(\langle\Lambda^c,\Gamma(F_d)\rangle\big)_{c,d}$ is unitriangular for any linear order that extends dominance. Since the products $\Lambda^c$ form a basis of $\NSym$, the $2^{n-1}$ functions $\Gamma(F_d)$ are linearly independent, and $2^{n-1}$ is the dimension of the component of degree $n$ of $\QSym$.
\end{proof}

We now close the point left open after Proposition~\ref{prop:Ushuffle}.

\begin{thm}\label{thm:rqsym}
On the relation between $\RQSym$ and $\QSym$.
	\begin{enumerate}[label=(\alph*)]
		\item $\RQSym$ is the span of the dual record power sums, and the $\mathbf P^*_c$, with $c$ a composition, form a basis of it. In particular, the dual record symmetric functions of the forests of order $n$ span a space of dimension $2^{n-1}$, with basis the $\cR^*_{F_d}$, for the compositions $d$ of $n$.
		\item  $\mathcal U$ restricts to an isomorphism of Hopf algebras from $\RQSym$ onto $\QSym$.
	\end{enumerate}
		Equivalently, the matrix $\big(\peel_c(F)\big)$, with rows indexed by the forests $F$ of order $n$ and columns by the compositions $c$ of $n$, has rank $2^{n-1}$.
\end{thm}

\begin{proof}
	By Theorem~\ref{thm:theta}(b) and Lemma~\ref{lem:depth}, $\mathcal U$ sends the $2^{n-1}$ elements $\cR^*_{F_d}$ to a basis of the component of degree $n$ of $\QSym$, so they are linearly independent. By~\eqref{eq:dual-expansion}, they lie in the span of the dual record power sums of degree $n$, which has dimension $2^{n-1}$, so they form a basis of it. Hence $\RQSym$, which contains them and lies in that span, is the span, and $\mathcal U$ maps a basis of each of its homogeneous components to a basis of the corresponding component of $\QSym$, which proves~(a) and~(b). For the last statement, the class of the power sum of the interval partition with Foata composition $c$ takes the value $(c_1-1)!\cdots(c_k-1)!\,\peel_{(c_k,\dots,c_1)}(F)$ on $\cR^*_F$, by~\eqref{eq:dual-expansion} and Proposition~\ref{prop:Ushuffle}. So, by duality, the $\cR^*_F$ span the span of the $\mathbf P^*_c$ exactly when no nonzero linear combination of these classes vanishes on every $\cR^*_F$, that is, exactly when the vectors $\big(\peel_c(F)\big)_c$ span.
\end{proof}

\begin{rem}\label{rem:lie}
	Theorem~\ref{thm:rqsym} also has a Lie-theoretic proof.  By Proposition~\ref{prop:Ushuffle}, the graded dual of the span of the dual record power sums is the free associative algebra on the primitive forms $g_n$, that is, the enveloping algebra of the free Lie algebra on the $g_n$. The graded dual of $\Hck$ is the enveloping algebra of the Lie algebra $L$ of rooted trees, which is free~\cite[Corollary~3.3 and Theorem~8.4]{Foi02}. Let $\varphi\colon\Hck\to\operatorname{span}\{\mathbf P^*_c\}$ be the record map, with its image regarded inside the span of the dual record power sums. Then $\varphi$ is onto exactly when its graded transpose $\varphi^*$ is injective, and since an element of minimal degree in the kernel of $\varphi^*$ is primitive~\cite[Proposition~3.9]{MM65}, it suffices that each $\varphi^*(g_n)$ lie outside $[L,L]$. This is detected by the primitive elements $\ell_n$ of $\Hck$, the coefficients of $\log\sum_kP_kt^k$, whose pairing with $[L,L]$ vanishes. Indeed, $\langle\ell_n,\varphi^*(g_n)\rangle$ is the coefficient of $\mathbf P^*_{(n)}$ in $\cR^*(\ell_n)$, which is nonzero, since letting the variables commute and dividing by $k!$ sends $\cR^*_{P_k}$ to $h_k$, and hence $\cR^*(\ell_n)$ to $p_n/n$. 
\end{rem}

\begin{cor}\label{cor:HT}
	For forests $F$ and $F'$, $\cR_F=\cR_{F'}$ if and only if $\Gamma(F)=\Gamma(F')$. 
\end{cor}

\begin{proof}
	By Theorems~\ref{thm:theta} and~\ref{thm:rqsym}, $\Gamma(F)=\mathcal U(\cR^*_F)$,  $\mathcal U$ is injective on $\RQSym$, and $\cR_F$ and $\cR^*_F$ have the same coefficients.
\end{proof}

Therefore, Theorem~\ref{thm:complete_invariant} is equivalent to the case of forests of~\cite[Theorem~5.1]{HT17}.


\subsection{The grafting $1$-cocycles}
By Theorem~\ref{thm:Connes_Kreimer}, a morphism of Hopf algebras out of $\Hck$ is determined by the $1$-cocycle that it intertwines with $\Bp$. The simplest $1$-cocycle lives on $\Q[x]$, with $x$ primitive. In the basis of divided powers $x^{(m)}=x^m/m!$, the coproduct is $\Delta x^{(m)}=\sum_kx^{(k)}\otimes x^{(m-k)}$, and integration $I(g)=\int_0^xg$ sends $x^{(m)}$ to $x^{(m+1)}$. Connes and Kreimer observed that $I$ is a $1$-cocycle, the natural generator of the first cohomology of $\Q[x]$~\cite[(96)--(97)]{CK98}.

\begin{prop}\label{prop:ex}
	The \dfn{exponential specialization} $\mathrm{ex}\colon\QSym\to\Q[x]$, which sends $M_\alpha$ to $x^{(n)}$ if $\alpha=(1^n)$ and to $0$ otherwise, is a morphism of Hopf algebras, and $\mathrm{ex}\circ\Qplus=I\circ\mathrm{ex}$.
\end{prop}

\begin{proof}
	The graded dual of $\Q[x]$ is the polynomial algebra $\Q[y]$, with $y$ primitive and $y^m$ dual to $x^{(m)}$. Since $\langle S_1^m,M_\alpha\rangle$ is $1$ if $\alpha=(1^m)$ and $0$ otherwise, $\mathrm{ex}$ is the transpose of the morphism of Hopf algebras $\Q[y]\to\NSym$ that sends $y$ to the primitive element $S_1$, so it is a morphism of Hopf algebras. In $\Qplus(M_\alpha)=M_{(1,\alpha)}+M_{(\alpha_1+1,\alpha_2,\dots)}$, the second term never has all its parts equal to $1$, and the first does exactly when $\alpha=(1^n)$, so $\mathrm{ex}(\Qplus(M_{(1^n)}))=x^{(n+1)}=I(x^{(n)})$, and both sides vanish on the other $M_\alpha$.
\end{proof}

The exponential specialization keeps from $\Gamma(F)$ only the number of increasing labelings of $F$, which grafting leaves unchanged, since the new root must carry the label $1$. So the four grafting operators match, and the morphisms between their algebras form the commutative diagram of Figure~\ref{fig:comm_diagram}, in which a forest is seen, from left to right, through the record partitions of its labelings, through its weak $P$-partitions, and through its increasing labelings.

\begin{cor}[{Hook length formula for rooted forests~\cite[Theorem~3]{But63}, \cite[Section~22]{Sta72}, \cite[Exercise~5.1.4--20]{Knu98}}]\label{cor:hook}
	For every forest $F$ of order $n$, $\mathrm{ex}(\Gamma(F))=x^n/\prod_v|\sub(v)|$. In particular, $F$ has $n!/\prod_v|\sub(v)|$ increasing labelings.
\end{cor}

\begin{proof}
	By Lemma~\ref{lem:Gammagraft} and Proposition~\ref{prop:ex}, $\mathrm{ex}\circ\Gamma$ is an algebra morphism that turns $\Bp$ into $I$. So, by induction on the order, it sends a tree $\Bp(G)$ of order $m$ to $I\big(x^{m-1}/\prod_{v\in G}|\sub(v)|\big)=x^m/\big(m\prod_{v\in G}|\sub(v)|\big)$, and $m$ is the size of the subtree of the root. By multiplicativity, it sends $F$ to $x^n/\prod_v|\sub(v)|$. On the other hand, $\mathrm{ex}(\Gamma(F))$ is $x^{(n)}$ times the number of weak $P$-partitions of $F$ with the distinct values $1,\dots,n$, that is, of its increasing labelings.
\end{proof}
 


\section{The commutative record symmetric function}\label{sec:sym}
  
Letting the variables commute defines a map $\chi\colon\NCSym\to\Sym$~\cite{RS06}, which sends $\bp_\pi$ to $p_{\lambda(\pi)}$, where $\lambda(\pi)$ lists the block sizes of $\pi$. The \dfn{commutative record symmetric function} of a forest $F$ of order $n$ is
\begin{equation}\label{def:Rco}
	\coR_F=\frac{\chi(\cR_F)}{n!}=\frac1{n!}\sum_Lp_{\lambda(\pi_F(L))}.
\end{equation}

\begin{rem}
The coefficients of $\coR_F$ in the power sums are nonnegative and add up to $1$: for a uniformly random labeling $L$ of $F$, the coefficient of $p_\lambda$ is the probability that the bonsai trees of $(F,L)$ have sizes $\lambda$, that is, $\coR_F=\bbE\big[p_{\lambda(\pi_F(L))}\big]$. Writing $N_m$ for the number of bonsai trees of order $m$, we have $p_{\lambda(\pi_F(L))}=\prod_mp_m^{N_m}$, so $\coR_F$ is the joint probability generating function of $(N_1,N_2,\dots)$, in $p_1,p_2,\dots$.
\end{rem}

\begin{prop}
\label{prop:symbasic}
The function $\coR_F$ is multiplicative (that is, $\coR_\emptyset=1$ and $\coR_{F_1F_2}=\coR_{F_1}\coR_{F_2}$), and satisfies the pruning recursion
	\begin{equation}\label{eq:comm-prune}
		\coR_F=\frac1n\sum_{v\in V(F)}p_{|\sub(v)|}\,\coR_{F\setminus\sub(v)}.
	\end{equation}
\end{prop}

\begin{proof}
	 A labeling of $F_1F_2$, with $|F_1|=a$ and $|F_2|=b$, amounts to a choice of the labels of $F_1$, in $\binom{a+b}{a}$ ways, and a
	labeling of each component, and its bonsai trees are those of the components. So
	$\chi(\cR_{F_1F_2})=\binom{a+b}{a}\chi(\cR_{F_1})\chi(\cR_{F_2})$, and dividing by $(a+b)!$ gives multiplicativity. For the recursion,
	each vertex $v$ carries the largest label in $(n-1)!$ labelings. Its bonsai tree is then $\sub(v)$, and since no vertex
	outside $\sub(v)$ has an ancestor inside it, the other bonsai trees are those of $F\setminus\sub(v)$, whose labelings, once
	standardized, occur equally often.
\end{proof}

Finally, observe that $n!\,\coR_F$ is the generating function of the labelings of $F$ by the sizes of their bonsai trees. When expanded in terms of the underlying variables, 
$
	n!\,\coR_F=\sum_{(L,c)}\prod_vx_{c(v)},
$
where we sum over all labelings $L$ of $F$, and all \dfn{colorings} $c$ of its vertices in which every vertex that is not a record has the color of its parent, so that colors may change only at records.

\begin{prop}\label{prop:commpeel}
	For every forest $F$,
	\[
		\coR_F=\sum\frac{p_{\lambda(A)}}{|A_1|\,|A_2|\cdots|A_k|},
	\]
	the sum over the peelings $\emptyset=A_0\subsetneq A_1\subsetneq\dots\subsetneq A_k=V(F)$ of $F$ into trees, where $\lambda(A)$ lists the sizes
	of its pieces. The weight $1/(|A_1|\cdots|A_k|)$ is the probability that the bonsai trees of a uniformly random labeling,
	in increasing order of root labels, are the pieces of this peeling.
\end{prop}

\begin{proof}
	The last piece of a peeling into trees is the subtree of a vertex $v$, and removing it leaves a peeling of $F\setminus\sub(v)$
	into trees, so the formula follows from~\eqref{eq:comm-prune} by induction on $n$, the factor $1/n$ being $1/|A_k|$. The
	bonsai trees, in increasing order of root labels, are the pieces exactly when, for each $j$, the root of the $j$-th piece carries the largest label of $A_j$.
	These events are independent, with probabilities $1/|A_j|$, since the position of the largest label of $A_j$ is
	independent of the relative order of the labels of $A_{j-1}$.
\end{proof}

\begin{thm}\label{thm:symfactor}
	For a nonempty forest $F$ with component trees $T_1,\dots,T_m$, the factorization of $\coR_F$ into irreducibles in
	$\Q[p_1,p_2,\dots]$ is $\coR_F=\coR_{T_1}\cdots\coR_{T_m}$, where the factor of a tree $T$ of order $k$ is normalized by
	$[p_k]\,\coR_T=1/k$. In particular, $\coR_F$ determines the multiset of the $\coR_{T_i}$.
\end{thm}

\begin{proof}
	For a tree $T$ of order $k$, the labelings with a single bonsai tree are those in which the root carries the label $k$,
	so there are $(k-1)!$ of them, and $[p_k]\,\coR_T=(k-1)!/k!=1/k$. A forest with several components has no such labeling,
	since each of its roots is a record, so this coefficient vanishes. A product of homogeneous polynomials of positive
	degrees cannot contain the monomial $p_k$, and the factors of a homogeneous polynomial are homogeneous, so $\coR_T$ is
	irreducible. Multiplicativity and unique factorization in $\Q[p_1,p_2,\dots]$ complete the proof, the normalization fixing
	the scalar factor.
\end{proof}

For example, if $F$ is a forest of paths whose orders are the parts of $\lambda$, it follows that $\coR_F=h_\lambda$. Indeed, $\cR_{P_n}=\mathbf h_{[n]}$ by Proposition~\ref{prop:path}
and~\cite[Theorem~3.4]{RS06}, $\chi(\mathbf h_{[n]})=n!\,h_n$ by~\cite[Theorem~2.1]{RS06}, and multiplicativity does the rest.

\begin{cor}\label{thm:reduction}
	The commutative record symmetric function distinguishes rooted forests if and only if it distinguishes rooted
	trees. That is, if and only if $\coR_{\Bp(G)}=\coR_{\Bp(G')}$ implies that $G$ and $G'$ are isomorphic.
\end{cor}

\begin{proof}
	If trees are distinguished, Theorem~\ref{thm:symfactor} recovers the component trees, and hence the forest. The converse
	is clear, and every tree is the grafting of a unique forest.
\end{proof}

\begin{rem}\label{rem:notcoalgebra}
The linear map $\overline\chi\colon\NCSym^*\to\Sym$ that sends $\bp^*_\sigma$ to $p_{\lambda(\sigma)}/n!$, for $\sigma\in\Pi_n$, is also a morphism of algebras. This follows from the same argument given in the proof of Proposition \ref{prop:symbasic}, and $	\overline\chi(\cR_{F_1F_2}^*)=\overline\chi(\cR_{F_1}^*) \ \overline\chi(\cR_{F_2}^*).$
Therefore,  $F\mapsto\coR_F$ is a morphism of algebras from $\Hck$ to $\Sym$.  However,  $F\mapsto\coR_F$ is not a morphism of	coalgebras. Since $\Sym$ is cocommutative, a morphism of coalgebras into $\Sym$ vanishes on $\tau\circ\Delta-\Delta$, where $\tau(a\otimes b)=b\otimes a$. But $\coR\otimes\coR$ sends
    $\tau\Delta\left(\inlineTree{\inlineYtree}\right)
  - \Delta\left(\inlineTree{\inlineYtree}\right)
  =
  \inlineTree{\inlineItwoforest}\otimes\inlineTree{\inlinePonetree}
  + 2\,\inlineTree{\inlinePonetree}\otimes\inlineTree{\inlinePtwotree}
  - \inlineTree{\inlinePonetree}\otimes\inlineTree{\inlineItwoforest}
  - 2\,\inlineTree{\inlinePtwotree}\otimes\inlineTree{\inlinePonetree}
$
	to $p_1\otimes p_2-p_2\otimes p_1\neq0$.  
\end{rem}  

\begin{rem}\label{rem:whynot}
	Neither ungrafting nor grafting descends to commuting variables. The dual power sums $\bp^*_{3|12}$ and $\bp^*_{23|1}$ have the same image $\frac16p_{21}$ under $\overline\chi$,	but $D$ kills the first and sends the second to $\bp^*_{12}$. Similarly, $\bp^*_{3|12}$ and $\bp^*_{13|2}$ have the same image under $\overline\chi$, but $\overline\chi\circ\Nplus$ sends them	to $\frac1{24}(2p_{211}+p_{31}+p_4)$ and $\frac1{24}(2p_{211}+p_{22}+p_4)$. In noncommuting variables, the block $\{1\}$ marks the bonsai tree of the root, and the induction goes through. In commuting variables, only the sizes of the bonsai trees remain, and nothing distinguishes the bonsai tree of the root from the others, so a new way of recovering the forest below the root is needed.
\end{rem}

And yet, despite all that is forgotten when the variables commute, all our computations suggest that an unlabeled forest can still be recovered
from its commutative record symmetric function.
\begin{conj}\label{conj:sym}
	The commutative record symmetric function is a complete invariant of rooted forests.
\end{conj}

By Corollary~\ref{thm:reduction}, it suffices to prove the conjecture for trees. Computations confirm it for all trees with at most $26$ vertices. That is, for the $8{,}991{,}343{,}381$ rooted trees through $26$ vertices. By Proposition~\ref{prop:commpeel}, the conjecture asks whether a tree is determined by its peelings into trees, counted
with the weights $1/(|A_1|\cdots|A_k|)$ and recorded only through the sizes of their pieces.
 
The whole joint distribution of the numbers of bonsai trees of each order is encoded by  $\coR_F$, so Conjecture~\ref{conj:sym} says that this distribution determines an unlabeled forest. Surprisingly, far less information seems to suffice.

\begin{conj}\label{conj:cumulant-hooks}
	The sequence whose $m$-th term is the expected number of bonsai trees of order $m$ in a uniformly random labeling is a complete invariant of rooted trees.
\end{conj}

\begin{rem}\label{rem:forests} In other words, a tree should be determined by how many bonsai trees of each order it has, on average.
On the other hand, Conjecture~\ref{conj:cumulant-hooks} fails for forests. The smallest counterexample has order $10$: The forest \ $\inlineTree{\inlinePonePonePfourPfourforest}$ \ of paths and the forest \ $\inlineTree{\inlinePtwoSfourPlantedYforest}$ have, on average, $4$, $1$, $2/3$ and $1/2$ bonsai trees of orders $1$, $2$, $3$ and $4$, respectively. They are not isomorphic.
\end{rem}



\subsection{The number of records}\label{sec:records-number}
 
For a labeling $L$ of a forest $F$, let $\mathrm{rec}(L)$ be the number of records of $(F,L)$.

\begin{prop}[Specialization at $p_i=t$]\label{prop:special}
	For every forest $F$ of order $n$,
	\[
		n!\,\coR_F\big|_{p_i=t}=\sum_Lt^{\mathrm{rec}(L)},
	\]
	the sum over the labelings $L$ of $F$. Equivalently, $\coR_F|_{p_i=t}$ is the probability generating function of the number of records of a uniformly random labeling.
\end{prop}

\begin{proof}
By definition, $n!\,\coR_F=\chi(\cR_F)=\sum_Lp_{\lambda(\pi_F(L))}$, the sum over the labelings $L$ of $F$, where $\lambda(\pi)$ is the partition formed by the sizes of the blocks of $\pi$. Each bonsai tree contains exactly one record, its root, and each record is the root of exactly one bonsai tree, so the record partition $\pi_F(L)$ has $\mathrm{rec}(L)$ blocks. The monomial $p_{\lambda(\pi_F(L))}$ is the product of one power sum for each block, so it has $\mathrm{rec}(L)$ factors, and setting $p_i=t$ for every $i$ turns it into $t^{\mathrm{rec}(L)}$. Summing over the labelings gives the formula.
\end{proof}

 Summed over the labeled forests, Proposition~\ref{prop:special} shows that the forest record function of~\cite{LRT25a}, the generating function $\sum_n\frac{z^n}{n!}\sum_Gt^{\mathrm{rec}(G)}$ over the labeled rooted forests $G$ on $[n]$, is a specialization of a symmetric function. Indeed, it is obtained from $\sum_F\coR_F/|\mathrm{Aut}(F)|$, over the unlabeled forests $F$, by sending $p_\lambda$ to $z^{|\lambda|}t^{\ell(\lambda)}$, and this symmetric function refines it by the shape of the forest and the sizes of its bonsai trees.
The number of records of a uniformly random labeling has the same distribution as the number of cuts in the random cutting of the forest of Meir and Moon~\cite{MM70,Jan06}, and its mean and variance are the first two cases of Janson's formula for its factorial moments~\cite[Lemma~4.3]{Jan06}. We include Janson's result for the sake of completeness, as we refer to it later. 

\begin{prop}[{\cite[Lemma~4.3]{Jan06}}]\label{prop:linear}
	For a uniformly random labeling of a forest $F$, the expected number of records is $\sum_v1/d(v)$, and its variance is
	\[
		\sum_v\frac1{d(v)}\Big(1-\frac1{d(v)}\Big)+2\!\!\sum_{\{v,w\}\text{ incomparable}}\frac{l(v,w)}{d(v)\,d(w)\,\big(d(v)+d(w)-l(v,w)\big)},
	\]
	where $l(v,w)$ is the number of common ancestors of $v$ and $w$.
\end{prop}
 
\begin{proof}
	The labels of any set of vertices are in uniformly random relative order. So $v$ is a record, that is, it carries the largest of the $d(v)$ labels on its path to the root, with probability $1/d(v)$, which gives the expectation. For the variance, write the number of records as a sum of indicators. If $v$ is an ancestor of $w$, the events that $w$ is a record and that $v$ is a record are independent, since the first leaves the relative order of the other labels on the path of $w$ uniformly random. If $v$ and $w$ are incomparable, both are records exactly when the largest of the $a+b-l$ labels on their two paths sits at $v$ and $w$ beats its own path, or symmetrically, where $a=d(v)$, $b=d(w)$ and $l=l(v,w)$. This happens with probability $\frac1{a+b-l}\big(\frac1a+\frac1b\big)$, so the covariance is $\frac{a+b}{ab(a+b-l)}-\frac1{ab}=\frac{l}{ab(a+b-l)}$.
\end{proof}

We close this section with the following  refinement of our conjecture.

\begin{conj}\label{conj:records}
	The distribution of the number of records of a uniformly random labeling, that is, the polynomial $\sum_Lt^{\mathrm{rec}(L)}$, determines a rooted forest up to isomorphism. 
\end{conj}

By Proposition~\ref{prop:special}, this polynomial is the specialization of $n!\,\coR_F$ at $p_i=t$, so Conjecture~\ref{conj:records} implies Conjecture~\ref{conj:sym}. Neither of Conjectures~\ref{conj:records} and~\ref{conj:cumulant-hooks} is known to imply the other. The record distribution sees all the moments of the total number of bonsai trees, but not how this number splits by order, while the expected numbers of bonsai trees of each order see that split, but only on average. The only linear information they share is their normalization and the mean number of records, $\sum_v1/d(v)$ (Proposition~\ref{prop:linear}). Conjecture~\ref{conj:records} is the analogue, for records, of the theorem of Loehr and Warrington that a one-variable specialization of their rooted chromatic polynomial distinguishes rooted trees~\cite[Theorem~17]{LW22}.

We verified Conjecture~\ref{conj:records} for all $70{,}082{,}143{,}979$ rooted trees with at most $28$ vertices and all forests with at most $27$ vertices. See Section~\ref{sec:final} for details of the computation. 


\section{Positivity}\label{sec:positivity}

The record symmetric function is positive in several bases of $\NCSym$, and each positivity says something about forests. In the power sums, its coefficients count labelings with a given record partition (Theorem~\ref{thm:uniform}). In the basis $\mathbf x$ of Bergeron, Hohlweg, Rosas and Zabrocki, whose elements are the classes of the simple modules of the partition lattice algebras, its coefficients count the labelings whose bonsai trees contain given blocks (Theorem~\ref{thm:x}). In the complete homogeneous basis, it is positive exactly for forests of paths (Theorem~\ref{thm:hpos}). Letting the variables commute turns the basis $\mathbf x$ into the products of cumulants, and the question of the Schur-positivity of $\coR_F$ leads to the signs of the cumulants themselves, which are governed by the overlap graphs of arcs on a circle (Theorem~\ref{thm:signedcum}).

\subsection{The complete homogeneous basis}\label{sec:hpos} 
We show that $F$ is a forest of paths if and only if $\cR_F$ is $\mathbf h$-positive, and that this occurs if and only if $\coR_F$ is $h$-positive. 

For a composition $c=(c_1,\dots,c_k)$, let $\operatorname{rev}(c)=(c_k,\dots,c_1)$ be its \dfn{reverse}. By Theorem~\ref{thm:uniform}, for every set partition $\pi$, the number of labelings of $F$ with record partition $\pi$ is
$\prod_{B\in\pi}(|B|-1)!\,\peel_{\operatorname{rev}\Foata(\pi)}(F)$.

\begin{lem}
\label{lem:hcoef}
	Let $F$ be a forest.  Then $\cR_F=\sum_\sigma a_\sigma\,\mathbf h_\sigma$, where $a_\sigma=\sum_{\pi\ge\sigma}\mu(\sigma,\pi)\,\peel_{\operatorname{rev}\Foata(\pi)}(F)$.
\end{lem}

\begin{proof}
    We have $\cR_F=\sum_\pi|\mu(\hat0,\pi)|\,\peel_{\operatorname{rev}\Foata(\pi)}(F)\,\bp_\pi.$ This follows from $\prod_{B\in\pi}(|B|-1)!=|\mu(\hat0,\pi)|$, and Theorem~\ref{thm:uniform}. By~\eqref{eq:h-basis}, $\sum_\sigma a_\sigma\,\mathbf h_\sigma=\sum_\pi|\mu(\hat0,\pi)|\big(\sum_{\sigma\ge\pi}a_\sigma\big)\bp_\pi$ for any coefficients $a_\sigma$. So $\cR_F=\sum_\sigma a_\sigma\,\mathbf h_\sigma$ exactly when $\sum_{\sigma\ge\pi}a_\sigma=\peel_{\operatorname{rev}\Foata(\pi)}(F)$ for every $\pi$, and M\"obius inversion, in its dual form~\cite[Proposition~3.7.2]{Sta12}, gives the formula.
\end{proof}

\begin{thm}\label{thm:hpos}
	For a forest $F$, the following conditions are equivalent:
	  (a) $F$ is a forest of paths, (b) $\cR_F$ is $\mathbf h$-positive, and (c) $\coR_F$ is $h$-positive.
	Additionally, if $F=P_{a_1}P_{a_2}\cdots P_{a_\ell}$ is a forest of paths, then
	\[
		\cR^*_F=\mathbf h^*_{[a_1]}\shuffle\dots\shuffle\mathbf h^*_{[a_\ell]}=\sum_{(B_1,\dots,B_\ell)}\mathbf h^*_{\{B_1,\dots,B_\ell\}}\qquad\text{and}\qquad\coR_F=h_{a_1}h_{a_2}\cdots h_{a_\ell},
	\]
	the sum over the ordered set partitions $(B_1,\dots,B_\ell)$ of $[n]$ with $|B_i|=a_i$ for every $i$, where $\mathbf h^*_\pi$ is the image of $\mathbf h_\pi$ under the dual map. 
\end{thm}

\begin{proof}
	\emph{(a) implies (b).} By Propositions~\ref{prop:path} and~\ref{prop:mult}, $\cR^*_F=\mathbf h^*_{[a_1]}\shuffle\dots\shuffle\mathbf h^*_{[a_\ell]}$. By~\eqref{eq:shuffle}, this shuffle is the sum, over the ordered set partitions $(B_1,\dots,B_\ell)$ of $[n]$ with $|B_i|=a_i$, of the terms in which the $i$-th factor is transported to $B_i$. For fixed blocks, these terms are indexed by the set partitions $\sigma$ below $\pi=\{B_1,\dots,B_\ell\}$, each with coefficient $\prod_{C\in\sigma}(|C|-1)!$, so they add up to $\mathbf h^*_\pi$ by~\eqref{eq:h-basis}.
 
	\emph{(b) implies (c).} By~\cite[Theorem~2.1]{RS06}, $\chi(\mathbf h_\pi)=\pi!\,h_{\lambda(\pi)}$, where $\pi!=\prod_{B\in\pi}|B|!$. In particular, $\coR_{P_n}=h_n$, so $\coR_F=h_{a_1}\cdots h_{a_\ell}$ by multiplicativity.
 
	\emph{(c) implies (a).} Suppose first that $F$ is a tree $T$ with $n$ vertices and root $r$. By Lemma~\ref{lem:hcoef} and~\cite[Theorem~2.1]{RS06}, $\coR_T=\frac1{n!}\sum_\sigma\sigma!\,a_\sigma\,h_{\lambda(\sigma)}$. We add up the coefficients of the $h_\lambda$ for which $\lambda$ has two parts. They come from the set partitions $\sigma$ with two blocks, for which the only set partitions above $\sigma$ are $\sigma$ itself and $\hat1$, with $\mu(\sigma,\hat1)=-1$. If $b$ is the size of the block of $\sigma$ containing $n$, then their reverse Foata composition  is  $\operatorname{rev}\Foata(\sigma)=(n-b,b)$. A peeling of $T$ with pieces of sizes $n-b$ and $b$ removes the subtree of a vertex $v\ne r$ with $b$ vertices, and $T$ has exactly one peeling with a single piece, so $a_\sigma$ is the number of vertices $v\ne r$ with $|\sub(v)|=b$, minus $1$. For a given $b$, there are $\binom{n-1}{b-1}$ such set partitions $\sigma$, and $\frac{b!\,(n-b)!}{n!}\binom{n-1}{b-1}=\frac bn$. So the sum of the coefficients of the $h_\lambda$ with two parts is
	\[
		\sum_{b=1}^{n-1}\frac bn\Big(\#\{v\ne r:\ |\sub(v)|=b\}-1\Big)=\frac1n\sum_{v\ne r}|\sub(v)|-\frac{n-1}2.
	\]
	The sum $\sum_{v\ne r}|\sub(v)|$ counts the pairs $(v,w)$ with $v\ne r$ and $w\in\sub(v)$. Those with $v\ne w$ are the pairs of comparable vertices not involving $r$, and those with $v=w$ correspond to the $n-1$ pairs $\{r,w\}$, so the sum is the number of pairs of comparable vertices. Since there are $\binom n2$ pairs of vertices, the sum of the coefficients is $-\frac1n$ times the number of pairs of incomparable vertices. If $T$ is not a path, two children of a vertex are incomparable, so this sum is negative, and some coefficient is negative.
 
	Now let $F$ be any forest with a component that is not a path, of order $k$. By multiplicativity, $\coR_F$ is the product of the $\coR_C$ over the components $C$ of $F$, and the coefficient of $h_{|C|}$ in $\coR_C$ is $a_{\hat1}=\peel_{(|C|)}(C)=1$. Consider the partitions $\lambda$ obtained from the sizes of the components by splitting one part equal to $k$ into two parts. A term $h_\lambda$ of the product arises when one factor contributes two parts and the others contribute $h_{|C|}$, and comparing the largest elements of the multisets of parts shows that the factor contributing two parts comes from a component of order $k$, with the two parts split from $k$. So the sum of the coefficients of these $h_\lambda$ in $\coR_F$ is the sum, over the components $C$ of order $k$, of $-\frac1k$ times their numbers of pairs of incomparable vertices, which is negative.
\end{proof}

\subsection{Cumulants and the record symmetric functions}\label{sec:cumulants}

A lesser-known basis of $\NCSym$ was introduced by Bergeron, Hohlweg, Rosas and Zabrocki  as the image, under a Frobenius map, of the simple modules of the partition lattice algebras~\cite[Theorem~2.6]{BHRZ}. It is defined as
\[
\mathbf x_\sigma=\sum_{\tau\le\sigma}\mu(\tau,\sigma)\,\bp_\tau,
\qquad\text{or equivalently as}\qquad\bp_\pi=\sum_{\sigma\le\pi}\mathbf x_\sigma.
\]

The relation $\bp_\pi=\sum_{\sigma\le\pi}\mathbf x_\sigma$ has a classical counterpart in  the Hopf algebra of symmetric functions.  
\begin{defn} 
    \label{def:cummulants}
The \dfn{cumulants} $\kappa_k$ are the symmetric functions given by
\[
	\sum_{k\ge1}\kappa_k\frac{z^k}{k!}=\log\Big(1+\sum_{j\ge1}p_j\frac{z^j}{j!}\Big).
\]
\end{defn}

\begin{ex}
\label{ex:cummulant_bases}
The first signed cumulants are $\kappa_1=e_1=s_1$, 
$
-\kappa_2=2e_2=2s_{11}, $
	$\kappa_3=3e_3+3e_{21}=3s_{21}+6s_{111},$
    and 
	$-\kappa_4=4e_4+8e_{31}+10e_{22}+4e_{211}=4s_{31}+14s_{22}+26s_{211}+26s_{1111}.
$
\end{ex}

If the power sums are read as the \dfn{moments} $\bbE[X^j]$ of a random variable $X$, the $\kappa_k$ are its cumulants:
the first two are the mean and the variance, and cumulants add over independent variables.
Expanding the logarithm turns each moment into a sum over set partitions: with
$\kappa_\lambda=\prod_i\kappa_{\lambda_i}$,
$
	p_{\lambda(\pi)}=\sum_{\sigma\le\pi}\kappa_{\lambda(\sigma)},
$
which is the \dfn{moment--cumulant formula} on the lattice of set partitions~\cite{Spe83,RoSh00}.  By M\"obius inversion, $\kappa_n=\sum_{\pi\in\Pi_n}\mu(\pi,\hat1)\,p_{\lambda(\pi)}$.

\begin{prop}\label{prop:lift}
Let $\chi : \NCSym \to \Sym$ be the projection map obtained by letting the variables commute.
Then, for every set partition $\sigma$, 
\[\chi(\mathbf x_\sigma)=\kappa_{\lambda(\sigma)}
\]
\end{prop}

\begin{proof}
	The interval below $\sigma$ is the product of the lattices of set partitions of its blocks.
	So the image of $\mathbf x_\sigma$ is the product, over the blocks of $\sigma$, of the elements
	$\sum_{\tau\in\Pi_k}(-1)^{\ell(\tau)-1}(\ell(\tau)-1)!\,p_{\lambda(\tau)}$, and by the
	exponential formula these are the $\kappa_k$.
\end{proof}
 Proposition~\ref{prop:lift} uncovers a second meaning for the basis $\mathbf x_\sigma$: it lifts the classical cumulants to $\NCSym$, and the relation $\bp_\pi=\sum_{\sigma\le\pi}\mathbf x_\sigma$ lifts the moment--cumulant formula.  

\begin{thm}\label{thm:x}
Let $F$ be a forest. The coefficient of $\mathbf x_\sigma$ in $\cR_F$ is the number of labelings of $F$ in which every block of $\sigma$ lies in a single bonsai tree. It depends only on the Foata composition of $\sigma$.
\end{thm}

\begin{proof}
	Since $\bp_\pi=\sum_{\sigma\le\pi}\mathbf x_\sigma$, we have
	$
		\cR_F=\sum_L\bp_{\pi_F(L)}=\sum_\sigma\#\{L:\ \sigma\le\pi_F(L)\}\,\mathbf x_\sigma.
	$
	Moreover, $\sigma\le\pi_F(L)$ means that every block of $\sigma$ lies in a single block of $\pi_F(L)$, and thus, in a single bonsai tree.   
    
    The coefficient of $\mathbf x_\sigma$ is the sum, over the set partitions $\pi\ge\sigma$, of the number of labelings with record partition $\pi$, which depends only on the Foata composition of $\pi$ (Theorem~\ref{thm:uniform}).  So it suffices to show that the Foata compositions of the set partitions $\pi\ge\sigma$, counted with multiplicity, depend only on that of $\sigma$.
    Write the blocks of $\sigma$ as $B_1,\dots,B_k$, in decreasing order of their maxima. A set partition $\pi\ge\sigma$ can be encoded by a set partition of $\{1,\dots,k\}$, which says which blocks of $\sigma$ are merged. The maximum of a merged block is that of its constituent $B_i$ with the smallest index $i$, so the blocks of $\pi$ appear, in decreasing order of their maxima, in increasing order of
	these smallest indices. Hence the Foata composition of $\pi$ is determined by the set partition of $\{1,\dots,k\}$ and the sizes $|B_1|,\dots,|B_k|$.
\end{proof}

Letting the variables commute, Proposition~\ref{prop:lift} turns Theorem~\ref{thm:x} into a positive expansion of the commutative record symmetric function $\coR_F$ in the cumulants. We call the coefficients $[\kappa_{(k,1^{n-k})}]\,\coR_F$, for $2\le k\le n$, indexed by the hooks $(k,1^{n-k})$, the \dfn{hook coefficients} of $\coR_F$.

\begin{cor}\label{cor:co}
Let $F$ be a  forest of order $n$.
	Then, all coefficients of $\coR_F$ in the cumulants are nonnegative, and for $2\le k\le n$, the hook coefficients are given by
	\[
		[\kappa_{(k,1^{n-k})}]\,\coR_F=\sum_{|S|=k}\frac{\big|\bigcap_{v\in S}A(v)\big|}{\big|\bigcup_{v\in S}A(v)\big|},
	\]
	where $S$ runs over the sets of $k$ vertices of $F$, and where $A(v)$ is the set formed by $v$ and its ancestors.
\end{cor}

\begin{proof}
	
    By Theorem~\ref{thm:x} and Proposition~\ref{prop:lift}, $\coR_F=\frac1{n!}\sum_\sigma\#\{L:\ \sigma\le\pi_F(L)\}\,\kappa_{\lambda(\sigma)}$, which has nonnegative coefficients. For $\lambda=(k,1^{n-k})$, a set partition of type $\lambda$ is determined by its block $K$ with $k$ elements, and $\sigma\le\pi_F(L)$ means that the vertices labeled by $K$ lie in a single bonsai tree. So the coefficient of $\kappa_\lambda$ is the sum, over the sets $S$ of $k$ vertices, of the proportion of the labelings in which the vertices of $S$ lie in a single bonsai tree.
 
	Each vertex $v$ lies in the bonsai tree headed by the vertex of $A(v)$ with the largest label. So the vertices of $S$ lie in a single bonsai tree exactly when the sets $A(v)$, for $v\in S$, have the same vertex with the largest label, that is, when the vertex with the largest label in $\bigcup_{v\in S}A(v)$ lies in $\bigcap_{v\in S}A(v)$. Since each vertex of the union is equally likely to carry its largest label, this happens in a proportion $\big|\bigcap_{v\in S}A(v)\big|/\big|\bigcup_{v\in S}A(v)\big|$ of the labelings.\end{proof}

 \begin{rem}\label{rem:hooks-leaves}
	The hook coefficients carry visible structural information. For instance, if $T$ is a tree of order $n\ge3$ with $\ell$ leaves, then $n(n-1)\,\mathbb E[N_{n-1}]=\ell+(n-1)\,\epsilon$, where $\epsilon=1$ if the root of $T$ has exactly one child, and $\epsilon=0$ otherwise. Indeed, a bonsai tree of order $n-1$ leaves out either a leaf carrying the label $n$, while the root carries the largest of the other labels, or a root whose only child carries the label $n$. Since $\ell\le n-2$ when the root has one child, the coefficient $[\kappa_{(n-1,1)}]\,\coR_T=1+\mathbb E[N_{n-1}]$ determines the number of leaves of $T$.
\end{rem}

To see what Conjecture~\ref{conj:cumulant-hooks} says about symmetric functions, let $N_m$ be the number of bonsai trees of order $m$ in a uniformly random labeling of a tree $T$ of order $n$. By Corollary~\ref{cor:co}, for $2\le k\le n$, the coefficient of $\kappa_{(k,1^{n-k})}$ in $\coR_T$ is the expected value of $\sum_B\binom{|B|}k=\sum_m\binom mk\,N_m$, where $B$ runs over the bonsai trees. Since $\binom mk=0$ for $m<k$ and $\binom kk=1$, this system is triangular, and together with the identity $\sum_mm\,N_m=n$, it shows that the hook coefficients and the expected values of the $N_m$ determine each other. So Conjecture~\ref{conj:cumulant-hooks} says that a tree is determined by the coefficients of its commutative record symmetric function on the hooks of the cumulant basis. By Corollary~\ref{thm:reduction}, it implies Conjecture~\ref{conj:sym}, and since hook coefficients are much easier to compute than the whole of $\coR_T$, it is what allowed us to check both conjectures for all trees of order at most $26$.

 \subsection{Signed cumulants}\label{sec:signed}
 Proposition~\ref{prop:lift} drew our attention to the cumulants themselves, as symmetric functions. 
 We show that, when expressed in the elementary basis, the cumulants alternate in sign according to their degree (Example \ref{ex:cummulant_bases}). 

\begin{figure}[htbp]
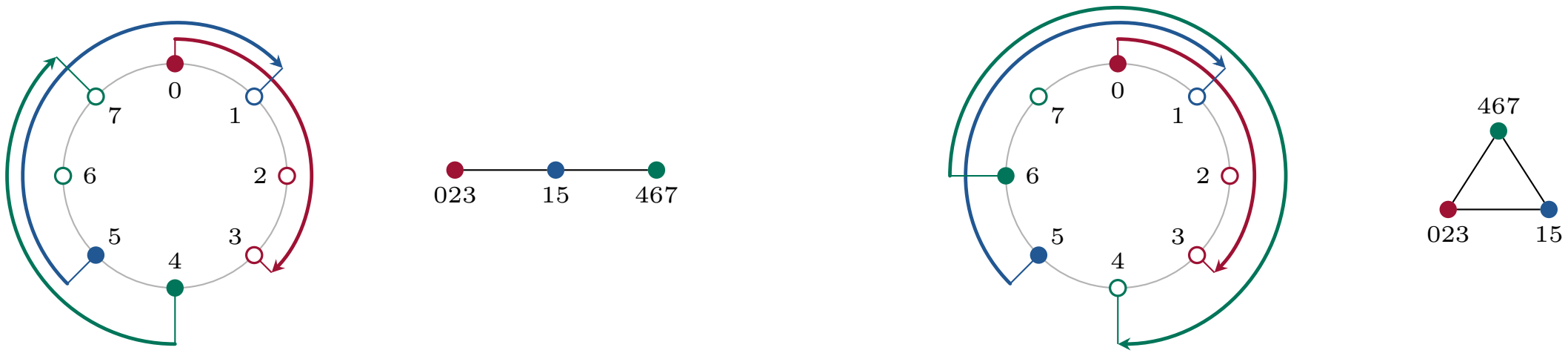

	\centering
	\begin{subfigure}[b]{0.49\textwidth}
		\centering
		\vc{\MarkedPartitionPath}\hspace{0.4cm}%
        \raisebox{10pt}{\vc{\OverlapGraphPath}}
		\caption{}
		\label{fig:marked-path}
	\end{subfigure}%
	\hfill
	\begin{subfigure}[b]{0.49\textwidth}
		\centering
		\vc{\MarkedPartitionTriangle}\hspace{0.4cm}%
		\vc{\OverlapGraphTriangle}
		\caption{}
		\label{fig:marked-triangle}
	\end{subfigure}
	\caption{Two marked partitions of $\mathbb Z/8\mathbb Z$ with the same blocks $023$, $15$, and $467$. In~(a) the starts are $0$, $4$, and $5$, and the overlap graph is a path, thus $\theta=1$. In~(b) the starts are $0$, $5$, and $6$, and the overlap graph becomes a triangle, thus $\theta=2$.}
	\label{fig:marked}
\end{figure}

Fix $n\ge1$, and place $0,1,\dots,n-1$ clockwise on a circle. A \dfn{marked partition} $(\pi,s)$ of $\mathbb Z/n\mathbb Z$ is a set partition $\pi$ together with a \dfn{start} $s_B\in B$ for each block $B$. The \dfn{arc} of $B$ is the shortest clockwise interval $\{s_B,s_B+1,\dots\}$ containing $B$. Note that it may contain points of other blocks. The \dfn{overlap graph} $G(\pi,s)$ has the blocks of $\pi$ as vertices, two blocks being adjacent when their arcs meet, that is, when one of the arcs contains the start of the other block (see Figure \ref{fig:marked}). 

For a graph $G$ with $\ell$ vertices and chromatic polynomial $\chi_G(q)$, let $\theta(G)$ be a signed version of the linear part of its chromatic polynomial. That is, $\theta(G)=(-1)^{\ell-1}[q^1]\,\chi_G(q)$. Since the coefficients of chromatic polynomials alternate in sign~\cite{Whi32,Rea68}, $\theta(G)\ge0$, with equality exactly when $G$ is disconnected.
 
\begin{thm}\label{thm:signedcum}
	For every $n\ge1$,
	$
		(-1)^{n-1}\kappa_n=\sum_{(\pi,s)}\theta\big(G(\pi,s)\big)\,e_{\lambda(\pi)},
	$
	the sum over the marked partitions of $\mathbb Z/n\mathbb Z$. Thus, the signed cumulant $(-1)^{n-1}\kappa_n$ is $e$-positive, and therefore Schur-positive.
\end{thm}
 
\begin{proof}
	Cutting a cyclically ordered set of $k$ points into arcs of sizes $\lambda$, each arc starting at its first point, can be done in $k\,(\ell(\lambda)-1)!/\prod_im_i(\lambda)!$ ways, and by the Newton--Girard formula,
	$
		p_k=\sum_{\lambda\vdash k}(-1)^{k-\ell(\lambda)}\,\frac{k\,(\ell(\lambda)-1)!}{\prod_im_i(\lambda)!}\,e_\lambda.
	$
	Therefore, $p_k$ is a signed sum over the ways of cutting a necklace of $k$ beads into marked arcs. Identify $[n]$ with $\mathbb Z/n\mathbb Z$, and substitute this into $\kappa_n=\sum_\pi\mu(\pi,\hat1)\prod_{B\in\pi}p_{|B|}$, each block $B$ carrying the cyclic order induced by $\mathbb Z/n\mathbb Z$. A term is then a set partition $\pi$ together with a cutting of each of its blocks into marked arcs, and these arcs form a marked partition $(\sigma,s)$ refining $\pi$. Conversely, a marked partition $(\sigma,s)$ and a coarser $\pi$ arise in this way exactly when, within each block of $\pi$, the blocks of $\sigma$ are runs beginning with their starts, that is, when they have pairwise disjoint arcs, since two clockwise intervals meet exactly when one contains the start of the other.
 
	So, for a fixed $(\sigma,s)$ with $\ell$ blocks, the set partitions $\pi$ that occur are the partitions of the vertices of $G(\sigma,s)$ into independent sets, and
	$
		\kappa_n=\sum_{(\sigma,s)}(-1)^{n-\ell}\,e_{\lambda(\sigma)}\sum_\pi\mu(\pi,\hat1).
	$
	Since $\chi_G(q)=\sum_\pi q(q-1)\cdots(q-|\pi|+1)$ over these partitions, and the coefficient of $q$ in $q(q-1)\cdots(q-j+1)$ is $(-1)^{j-1}(j-1)!=\mu(\pi,\hat1)$ when $|\pi|=j$, the inner sum is $[q^1]\,\chi_G(q)=(-1)^{\ell-1}\theta(G)$.
\end{proof}

The proof follows the method of Josuat-Verg\`es~\cite{JV13}, who expressed the classical cumulants of the $q$-semicircular law and of the free Poisson law through the Tutte polynomials of crossing graphs, a method also used by Arizmendi, Hasebe, Lehner and Vargas~\cite{AHLV15}. As there, the M\"obius sum over the partitions of the vertices of a graph into independent sets is, up to sign, the evaluation $T_G(1,0)$ of its Tutte polynomial when the graph is connected, and vanishes otherwise~\cite[Proposition~4.1]{JV13}.  
 
\begin{cor}\label{cor:orientations}
	The coefficient of $e_\lambda$ in $(-1)^{n-1}\kappa_n$ is the number of pairs formed by a marked partition $(\pi,s)$ of type $\lambda$ and an acyclic orientation of its overlap graph $G(\pi,s)$ whose only sink is the block containing $0$.
\end{cor}
 
\begin{proof}
	By a theorem of Greene and Zaslavsky~\cite[Theorem~7.3]{GZ83}, see also~\cite[Proposition~5.2]{JV13}, $\theta(G)$ is the number of acyclic orientations of a graph $G$ whose only source is a prescribed vertex. Reversing all the edges, it is also the number of those whose only sink is that vertex, an isolated vertex counting as a sink.
\end{proof}

\begin{rem}\label{rem:laplacian}
	Let $\mathcal L$ be the Laplacian matrix of a graph $G$. Evaluating Theorem~\ref{thm:signedcum} at the eigenvalues of $\mathcal L$, the power sums become $\operatorname{tr}(\mathcal L^k)$, and $e_k$ becomes the number $f_k(G)$ of rooted spanning forests of $G$ with $k$ edges, by a theorem of Kelmans and Chelnokov~\cite[(2.14)]{KC74}. So the cumulants of the sequence $\operatorname{tr}(\mathcal L^k)$ satisfy
	$
		(-1)^{n-1}\kappa_n=\sum_{(\pi,s)}\theta\big(G(\pi,s)\big)\prod_{B\in\pi}f_{|B|}(G)\ge0.
	$
\end{rem}
  
\begin{cor}\label{cor:xepos}
	For a partition $\lambda$ of $k$, let $c_\lambda$ be the coefficient of $e_\lambda$ in $(-1)^{k-1}\kappa_k$, and let $m_i(\lambda)$ be the number of parts of $\lambda$ equal to $i$. Then, for every set partition $\sigma$ of $[n]$ with $\ell(\sigma)$ blocks,
	\[
		(-1)^{n-\ell(\sigma)}\,\mathbf x_\sigma=\sum_{\pi\le\sigma}\ \prod_{B\in\sigma}\frac{c_{\lambda(\pi|_B)}\prod_im_i\big(\lambda(\pi|_B)\big)!}{|B|!}\ \mathbf e_\pi.
	\]
	In particular, $(-1)^{n-\ell(\sigma)}\,\mathbf x_\sigma$ is $\mathbf e$-positive.
\end{cor}

\begin{proof}
	Since $\bp_\tau=\sum_{\rho\ge\tau}\mathbf m_\rho$, the coefficient of $\mathbf m_\rho$ in $\mathbf x_\sigma$ is $\sum_{\tau\le\sigma\wedge\rho}\mu(\tau,\sigma)$. The interval $[\hat0,\sigma]$ is the product of the lattices of set partitions of the blocks of $\sigma$, and the M\"obius function is multiplicative, so this coefficient is the product, over the blocks $B$ of $\sigma$, of the coefficient of $\mathbf m_{\rho|_B}$ in $\mathbf x_{\hat1_B}$, where $\rho|_B$ is now the restriction of $\rho$ to $B$, and $\hat1_B$ is the set partition of $B$ with one block. On the other hand, if $\pi\le\sigma$, then $\rho\wedge\pi=\hat0$ exactly when $(\rho|_B)\wedge(\pi|_B)=\hat0$ for every block $B$ of $\sigma$. Comparing the coefficients of $\mathbf m_\rho$, if $\mathbf x_{\hat1_B}=\sum_\gamma a_\gamma\,\mathbf e_\gamma$ for every block $B$, then $\mathbf x_\sigma=\sum_{\pi\le\sigma}\prod_{B\in\sigma}a_{\pi|_B}\,\mathbf e_\pi$.

	It remains to compute the coefficients $a_\gamma$ of $\mathbf x_{[k]}$, for set partitions $\gamma$ of $[k]$. A permutation $w$ of $[k]$ acts on set partitions, and the linear map $\mathbf m_\rho\mapsto\mathbf m_{w(\rho)}$ sends $\bp_\tau$ to $\bp_{w(\tau)}$ and $\mathbf e_\gamma$ to $\mathbf e_{w(\gamma)}$, since their expansions only involve the lattice structure of $\Pi_k$. It fixes $\mathbf x_{[k]}$, so $a_\gamma$ only depends on the type $\lambda=\lambda(\gamma)$, and we write $a_\lambda$. By Proposition~\ref{prop:lift}, letting the variables commute sends $\mathbf x_{[k]}$ to $\kappa_k$. Since there are $k!/(\lambda!\prod_im_i(\lambda)!)$ set partitions of type $\lambda$, we get $\kappa_k=\sum_\lambda a_\lambda\,k!\,e_\lambda/\prod_im_i(\lambda)!$, so that $(-1)^{k-1}a_\lambda=c_\lambda\prod_im_i(\lambda)!/k!$. These numbers are nonnegative by Theorem~\ref{thm:signedcum}, and the signs combine to $\prod_{B\in\sigma}(-1)^{|B|-1}=(-1)^{n-\ell(\sigma)}$.
\end{proof}


\begin{rem}\label{rem:bhrz}
	In the language of Bergeron, Hohlweg, Rosas and Zabrocki~\cite{BHRZ}, $\mathbf x_\sigma$ is the image of a simple module of the semigroup algebra of $(\Pi_n,\wedge)$ under their Frobenius map. Under the Frobenius map of the semigroup algebra of $(\Pi_n,\vee)$, whose simple modules correspond to the monomial basis, $\mathbf e_\pi$ is the image of the quotient of this algebra by the ideal spanned by the set partitions $\tau$ with $\tau\wedge\pi\ne\hat0$. This span is an ideal, since $\tau\wedge\pi\ne\hat0$ implies $(\tau\vee\rho)\wedge\pi\ne\hat0$ for every set partition $\rho$. Through these two identifications with $\NCSym$, Corollary~\ref{cor:xepos} says that, up to sign, the class of each simple module of the first algebra is a nonnegative rational combination of the classes of these quotients of the second. It would be interesting to find a construction, such as a complex of modules, that explains this.
\end{rem}

 
\section{Final comments}\label{sec:final}
\begin{enumerate}[label=(\alph*),leftmargin=0em]
 
\item 
We verified Conjecture~\ref{conj:cumulant-hooks} for all trees with at most $26$ vertices. A C++ program generated all $8{,}991{,}343{,}381$ unlabeled rooted trees within this range, and computed their hook coefficients, multiplied by $\operatorname{lcm}(1,\dots,26)$ to make them integers. Since the vertices of $\bigcap_{v\in S}A(v)$ are those whose subtree contains $S$, Corollary~\ref{cor:co} gives
$
	[\kappa_{(k,1^{n-k})}]\,\coR_T=\sum_u\sum_S\frac1{\big|\bigcup_{v\in S}A(v)\big|},
$
the sum over the vertices $u$ of $T$ and the sets $S$ of $k$ vertices of $\sub(u)$. For such a set, $\bigcup_{v\in S}A(v)$ consists of the $d(u)-1$ ancestors of $u$ and the vertices on the paths from $S$ to $u$, and the program counts these sets by the number of such vertices. It sorts the trees of each order by their first three hook coefficients, and compares the full vectors only between trees that agree on these.   
No two of these trees agree on every hook coefficient.

We verified Conjecture~\ref{conj:records} for all trees with at most $28$ vertices and all forests with at most $27$ vertices. Since the record polynomials of trees are reducible in $\Q[t]$, the conjecture does not reduce to trees, and forests were checked directly. 
Giving the vertices independent uniform labels in $[0,1]$, the probability generating function of the number of records with label greater than a threshold $x$ is multiplicative over components, grafting acts on it by an integral in $x$, and at $x=0$ it is the record polynomial divided by $n!$. Using this, a second program evaluated the record polynomials at a fixed point modulo the prime $2^{61}-1$ for each of the $70{,}082{,}143{,}979$ trees and $70{,}082{,}143{,}978$ nonempty forests in this range, and recomputed the complete polynomials of every pair with equal values; no two coincide. 

The two computations took about $2$ and $7.5$ hours, respectively, on a laptop with an Intel Core~i7-1360P and $32$~GB of memory. The code for both computations is available at \url{https://github.com/adrianlillo/record_symmetric_function}.

\smallskip
 
\item 
The weak order quasisymmetric function $\Gamma(F)=\mathcal U(\mathcal R^*_F)$  (Theorem~\ref{thm:theta}(b)) appears as a flag quasisymmetric function in~\cite{LR26}. There, the parking functions of length $n$ label the maximal chains of a lattice $\Pi(n)$, and every principal ideal below its top element is the lattice of down-sets of a rooted forest $H$, its parking order forest. The flag quasisymmetric function of this ideal is $\operatorname{rev}\Gamma(H)=\operatorname{rev}\mathcal U(\mathcal R^*_H)$, where $\operatorname{rev}$ reverses compositions~\cite[Theorem~4.9]{LR26}. By Corollary~\ref{cor:HT} and Theorem~\ref{thm:complete_invariant}, two principal ideals of $\Pi(n)$ are therefore isomorphic if and only if they have the same flag $f$-vector, and by Lemma~\ref{lem:depth} the flag $f$-vectors of the ideals below the coatoms span a space of dimension $2^{n-1}$. The maximal chains of $\Pi(n)$ also correspond to rooted forests on $[n]$, and the record partition of such a forest is obtained by listing, spot by spot, the order of arrival of the parked cars and cutting this word before each left-to-right maximum~\cite[Proposition~7.1]{LR26}. In this way, the coproduct of Theorem~\ref{thm:hopf} becomes the splitting of maximal chains at their rooted elements~\cite[Proposition~7.4]{LR26}. 
\smallskip

\item
 We do not know a characterization for rooted forests with Schur-positive commutative record symmetric function. However, Schur-positivity becomes rare quickly: all rooted forests of order at most $3$ are Schur-positive, but only $169$ of the $1842$ forests of order $10$ are, and only
$3$ of the $719$ trees.
This question was examined in a short collaboration with E.~Bagno and D.~Garber, to whom we had communicated the commutative record symmetric function and Conjecture~\ref{conj:sym}. It remains open. \smallskip

 \end{enumerate}
 
\subsection*{AI disclosure} 
Long after formulating the main definitions and conjecture of this work, the authors engaged Claude Opus 5.5 (and, on occasion, ChatGPT) in its further development. Claude contributed to the mathematical exploration, bibliographical searches, computer algebra calculations (both with Python and C++), and the editing of the manuscript. The authors have verified all mathematical arguments, proofs, code and results, and are responsible for the contents of the manuscript. 
\bibliographystyle{alpha}
\bibliography{record_NCSym}
\end{document}